\documentclass[12pt,a4paper]{article}
\usepackage[T1]{fontenc}
\usepackage{lmodern}
\usepackage{amsmath,amssymb,amsthm,mathrsfs}
\usepackage{geometry,graphicx,booktabs,longtable}
\usepackage[hidelinks]{hyperref}
\allowdisplaybreaks[3]

\newtheorem{theorem}{Theorem}[section] \newtheorem{proposition}[theorem]{Proposition}
\newtheorem{lemma}[theorem]{Lemma} \newtheorem{corollary}[theorem]{Corollary}
\theoremstyle{definition}
\newtheorem{remark}[theorem]{Remark} 
\theoremstyle{plain}
\newtheorem{extheorem}{Theorem}

\newtheorem{exlemma}[extheorem]{Lemma} \newtheorem{exproposition}[extheorem]{Proposition}
\numberwithin{equation}{section}
\DeclareMathOperator{\arctanh}{arctanh}
\DeclareMathOperator{\sech}{sech}

\newcommand{\D}{\overline{\mathbb D}}
\newcommand{\C}{\mathbb C}
\newcommand{\R}{\mathbb R}

\newcommand{\norm}[1]{\lVert#1\rVert}
\newcommand{\vect}[1]{\boldsymbol{#1}}
\newcommand{\RR}{\mathcal R_{p\to q}}

\graphicspath{{figures/}}

\begin{document}
\title{$(p,q)$ Norms and Extremals of $2\times2$ Circulant Matrices}
\author{Di Wu\thanks{School of Science, Zhejiang University of Science and Technology,
Hangzhou 310023, P.R. China. E-mail address: \texttt{wudi08@mails.ucas.ac.cn}.
Supported by the Natural Science Foundation of Zhejiang Province of China (Grant
No.~LQ18A010002) and the National Natural Science Foundation of China (Grant
No.~12001488).}}
\date{}
\maketitle

\begin{abstract}
We characterize when the induced $(p,q)$ norm of a $2\times2$ complex circulant matrix is attained at a Fourier eigenvector, 
where $1\le p,q\le\infty$. After normalization at the constant vector, the problem is equivalent to the contractivity of a two-point inequality with a complex parameter.
For finite indices, the necessary and sufficient conditions are a local second-order condition in the constant direction together with the global comparison of the two Fourier directions.
The proof in the core case $1<p,q<2$ reduces the extremal problem to the disjointness of the ridge line and the coupling line in polar coordinates,
and then completes the argument by a hyperbolic change of variables and a positive factorization at the first intersection point, with no assumption $p\le q$.
The special exponent cases are characterized explicitly. We also construct, for every $n\ge3$, a counterexample given by a circulant matrix with strictly positive entries,
showing that local conditions together with spectral comparison cannot in general be promoted to sufficient multipoint conditions.
\end{abstract}
\begingroup\raggedright
\par\endgroup


\section{Introduction}
Let $\mathsf A=\operatorname{circ}(k_0,\ldots,k_{n-1})$ be a complex circulant matrix, with the convention $\mathsf A_{j\ell}=k_{\ell-j\pmod n}$, $0\le j,\ell<n$. 
Throughout, $\ell^p$ norms are taken with respect to counting measure, and we set $1/\infty=0$.
We write $\D=\{z\in\C:|z|\le1\}$ for the closed unit disc. The induced norm is
$$\norm{\mathsf A}_{p\to q}=\max_{\vect z\ne0}\RR(\vect z;\mathsf A),
\qquad\RR(\vect z;\mathsf A)=\frac{\norm{\mathsf A\vect z}_q}{\norm{\vect z}_p}.$$
When $p=1$, when $q=\infty$, or when $p=q=2$, the norm is obtained directly from the column norms, the row norms, or the largest modulus of an eigenvalue, respectively. 
For general indices, even though a circulant matrix is diagonalized by the Fourier transform, that transform does not preserve general $\ell^p$ norms,
so the induced norm cannot be read off from the spectral radius alone.

A circulant matrix corresponds to a convolution operator on a finite cyclic group. Finding all solutions of the corresponding Euler--Lagrange system is usually very difficult.
The following lemma shows, however, that for non-zero eigenvalues the associated Fourier eigenvectors satisfy the stationary-point equations for all $1<p,q<\infty$,
and hence provide natural candidate directions that are independent of the indices. This raises the natural question:
for which matrices is the norm attained at these Fourier eigenvectors? Let
$$\epsilon_n=e^{2\pi i/n}, \qquad
\vect e_m=(1,\epsilon_n^m,\ldots,\epsilon_n^{(n-1)m})^\top,
\qquad\lambda_m=\sum_{\ell=0}^{n-1}k_\ell\epsilon_n^{m\ell},$$
so that $\mathsf A\vect e_m=\lambda_m\vect e_m$.

\begin{lemma}[Fourier directions and modulation reduction]\label{lem:fourier-modulation}
Let $1<p,q<\infty$. If $\lambda_m\ne0$, then $\vect e_m$ is a stationary point of $\RR(\,\cdot\,;\mathsf A)$. 
Moreover, for all $1\le p,q\le\infty$ there is a circulant matrix $\mathsf A_m$ such that
$$\RR(\vect z;\mathsf A_m)=\RR(\mathsf D_m\vect z;\mathsf A),\qquad\mathsf D_m=\operatorname{diag}(1,\epsilon_n^m,\ldots,\epsilon_n^{(n-1)m}).$$
Consequently the norm of $\mathsf A$ is attained at $\vect e_m$ if and only if the norm of $\mathsf A_m$ is attained at the constant vector $\vect1$.
\end{lemma}

\begin{proof}Write $\varphi_s(\vect z)=(|z_j|^{s-2}z_j)_j$. At a point where $\mathsf A\vect z\ne0$, taking gradients with respect to the real inner product gives
$$\nabla\log\RR(\vect z;\mathsf A)=\frac{\mathsf A^*\varphi_q(\mathsf A\vect z)}{\norm{\mathsf A\vect z}_q^q}-\frac{\varphi_p(\vect z)}{\norm{\vect z}_p^p}.$$
A circulant matrix is normal and $|(\vect e_m)_j|=1$, so at $\vect z=\vect e_m$ both terms equal $\vect e_m/n$.
For the second assertion take $\mathsf A_m=\mathsf D_m^*\mathsf A\mathsf D_m$. Its first row is $(k_\ell\epsilon_n^{m\ell})_\ell$, so it is again circulant;
$\mathsf D_m$ is an isometry on every $\ell^s$, and $\mathsf D_m\vect1=\vect e_m$.
\end{proof}

The stationarity statement here refers specifically to Fourier eigenvectors and does not include arbitrary linear combinations within a repeated eigenspace.
If $\lambda_m=0$ the ratio vanishes and attains its global minimum, but the ratio functional need not be differentiable there. 
At endpoint indices, where differentiability may fail, one should use directional derivatives or subdifferentials.
In the two-point case the elliptic necessary condition of Theorem~\ref{thm:endpoints} 
is obtained by computing the second variation along differentiable curves on the boundary of the $\ell^\infty$ unit ball;
this pathwise test does not require a classical Hessian to be defined for the whole endpoint norm.

By the modulation reduction of Lemma~\ref{lem:fourier-modulation} it suffices to study the constant direction. 
Normalizing by $\lambda_0$ when $\lambda_0\ne0$, the constant vector yields the candidate norm $n^{1/q-1/p}$.
There are two obviously necessary requirements: the local second-order condition in the constant direction must hold,
and $|\lambda_m|\le1$ for all $m$. We prove that for $n=2$ these two conditions are sufficient,
and in Section~\ref{sec:multipoint} we show that for every $n\ge3$ there is a counterexample.

On the two-point space $\{-1,1\}$ let $d\nu=(\delta_{-1}+\delta_1)/2$. Every complex function is written as $f(\varepsilon)=a+b\varepsilon$,
and we set $T_\omega f(\varepsilon)=a+\omega b\varepsilon$. The norm of the two-point operator is the best constant in the following inequality:
\begin{equation}\label{two-point-inequality}
\left(\frac{|a+\omega b|^q+|a-\omega b|^q}{2}\right)^{1/q}
\le \norm{T_\omega}_{p\to q}
\left(\frac{|a+b|^p+|a-b|^p}{2}\right)^{1/p},
\qquad a,b\in\C.
\end{equation}
When an exponent equals $\infty$, the usual maximum norm is used. Taking $a=1$, $b=0$ gives $\norm{T_\omega}_{p\to q}\ge1$.
We say that the two-point inequality is contractive if \eqref{two-point-inequality} holds with constant $1$, that is, if $\norm{T_\omega}_{p\to q}=1$. 
Define
$$M_\omega=\begin{pmatrix}1+\omega&1-\omega\\1-\omega&1+\omega\end{pmatrix},
\qquad\Omega_{p,q}=\{\omega:\norm{T_\omega}_{p\to q}=1\}.$$
With $\vect z=(a+b,a-b)^\top$ the matrix of $T_\omega$ is $M_\omega/2$, hence
\begin{equation}\label{eq:matrix-two-point}
\norm{T_\omega}_{L^p(d\nu)\to L^q(d\nu)}
=2^{-1-1/q+1/p}\norm{M_\omega}_{p\to q}.
\end{equation}
Every $2\times2$ circulant matrix $\begin{pmatrix}u_0&u_1\\u_1&u_0\end{pmatrix}$ with $\lambda_0=u_0+u_1\ne0$ equals $\lambda_0 M_\omega/2$, where $\omega=(u_0-u_1)/(u_0+u_1)$.
If $\lambda_0=0$, a non-zero matrix cannot attain its maximum in the constant direction; the other Fourier direction is then handled by Lemma~\ref{lem:fourier-modulation}.

For $1\le p,q<\infty$ set
$$A_{p,q}=\{\omega\in\C:|(p-2)-(q-2)\omega^2|\le p-q|\omega|^2\}.$$
This is called the Weissler condition. The second variation near constant functions gives $\Omega_{p,q}\subseteq A_{p,q}$,
while the other Fourier eigenvector $(1,-1)^\top$ gives $\Omega_{p,q}\subseteq\D$.

The two-point inequality originates in the Hermite semigroup and in sharp Fourier inequalities.
Nelson's real-parameter hypercontractivity and Beckner's discrete method established this connection~\cite{Nelson1973,Beckner1975}. 
For $p\le q$, two-point contractivity passes to Hermite multipliers $\mathsf T_\omega H_j=\omega^jH_j$ by tensorization and a Gaussian limit. 
Here the Gaussian measure is $(2\pi)^{-1/2}e^{-x^2/2}\,dx$. Weissler~\cite{Weissler1979} proved the range of indices $1<p\le q<\infty$ excluding $3/2<p\le q<2$ and $2<p\le q<3$.
Ivanisvili--Nazarov~\cite{IvanisviliNazarov2022} settled the diagonal case $p=q$.
The preprint of Huang--Ivanisvili~\cite{HuangIvanisvili2026} claims to settle the remaining strictly off-diagonal indices by a matrix-flow method.
The present paper gives another elementary proof which simultaneously treats the two-point problem for $p>q$. For $p>q$ we make no corresponding tensorization assertion.

The real-parameter two-point contraction is a known result, and may be regarded as the two-point form of the real Gaussian hypercontractivity inequality, namely
\begin{exlemma}\label{thm:beckner}
For $1<p\le q<\infty$ and real $\omega$, if $|\omega|\le\sqrt{(p-1)/(q-1)}$,
then \eqref{two-point-inequality} holds with constant $1$. In particular, for real $v$,
$$\left(\frac{|1+v|^q+|1-v|^q}{2}\right)^{2/q}\le1+(q-1)v^2
\quad(q\ge2).$$
For $1<p\le2$, replacing $q$ by $p$ in the displayed inequality reverses its direction, with right-hand side $1+(p-1)v^2$.
\end{exlemma}

Boundedness, best constants and extremal functions for continuous Gaussian operators are also treated by Epperson~\cite{Epperson1989}, Lieb~\cite{Lieb1990}, 
Negr\'in~\cite{Negrin1995} and Janson~\cite{Janson1997}. Those continuous-operator results do not directly replace a proof of the discrete two-point problem.

\begin{theorem}\label{mainthm}
For all $1\le p,q\le\infty$,
$$\Omega_{p,q}=A_{p,q}\cap\D.$$
Here sets involving $\infty$ are extended according to the convention preceding Theorem~\ref{thm:endpoints}.
\end{theorem}
\begin{remark}\label{rem:main-ranges}
For finite indices $A_{p,q}$ is defined by the Weissler condition;
for infinite indices one may extend it as a set limit using the monotonicity of Proposition~\ref{prop:local-structure},
and the precise conventions and endpoint sets are given in Section~\ref{sec:endpoint-sets}.
If $p$ and $q$ lie on the same side of $2$, or if $p\le q$, then $A_{p,q}\subseteq\D$,
so that $\Omega_{p,q}=A_{p,q}$. If $q\le2\le p$, then $\Omega_{p,q}=A_{p,q}\cap\D=\D$.
These inclusions are stated in Proposition~\ref{prop:disk-inclusions}.
\end{remark}
For off-axis $\omega\in A_{p,q}$ with $1<p,q<2$, the proof yields a stronger geometric statement:
inside the candidate sector for the maximum,
$\mathscr R$ has no stationary point other than $z=1$ when it is regarded as a function of two real variables.
Moreover,
the circlewise maximum $M(r)=\max_{|z|=r}\mathscr R(z)$ is strictly increasing for $0<r<1$ and
converges to $1$ as $r\uparrow1$.
No claim is made that there is only one stationary point in the whole complex plane;
$z=-1$ is always another Fourier stationary point.
For the geometric interpretation and figures see Appendix~\ref{app:geometry};
for a direct proof of the strict sign of the third-order term on the boundary see Appendix~\ref{app:cubic}.

\section{Preliminaries and basic lemmas}\label{sec:prelim}
\subsection{Local conditions and parameter sets}
Define the real quadratic form
$$
Q_s(v)=(s-1)(\Re v)^2+(\Im v)^2,\qquad 1\le s<\infty.
$$
Let $\varepsilon\in\{-1,1\}$ have distribution $\nu$. For fixed $v\in\C$ and a real parameter $t$,
the expansion near constant functions is
$$
\norm{1+t v\varepsilon}_{L^s(d\nu)}^2
=\left(\frac{|1+tv|^s+|1-tv|^s}{2}\right)^{2/s}
=1+t^2Q_s(v)+o(t^2),\qquad t\to0.
$$

\begin{proposition}\label{prop:local-structure}
For finite indices the following two conditions are equivalent:
$$
\omega\in A_{p,q}
 \quad\Longleftrightarrow\quad
 Q_q(\omega v)\le Q_p(v)\quad(v\in\C).
$$
Consequently $\Omega_{p,q}\subseteq A_{p,q}\cap\D$.
When $1<p,q<\infty$ the two sets $\Omega_{p,q}$ and $A_{p,q}$ are both compact and convex,
symmetric about the real axis and about the origin,
and satisfy the duality relations $\Omega_{p,q}=\Omega_{q',p'}$, $A_{p,q}=A_{q',p'}$;
they increase monotonically in $p$ and decrease monotonically in $q$. Moreover,
for all $1\le p,q,t\le\infty$, the following composition relations hold:
$$
\begin{aligned}
\Omega_{p,q}\cdot\Omega_{q,t}&\subseteq\Omega_{p,t},\\
A_{p,q}\cdot A_{q,t}&\subseteq A_{p,t},\\
(A_{p,q}\cap\D)\cdot(A_{q,t}\cap\D)&\subseteq A_{p,t}\cap\D.
\end{aligned}
$$
Here sets $A$ involving $\infty$ are extended by the set-limit conventions in Section~\ref{sec:endpoint-sets}.
\end{proposition}
\begin{proof}
Write $\omega=\omega_1+i\omega_2$. The matrix of the quadratic form $Q_p(v)-Q_q(\omega v)$ is
$$
\mathsf W_{p,q}(\omega)=
 \begin{pmatrix}
 p-1-(q-1)\omega_1^2-\omega_2^2&(q-2)\omega_1\omega_2\\
 (q-2)\omega_1\omega_2&1-\omega_1^2-(q-1)\omega_2^2
 \end{pmatrix}.
$$
Its trace is $p-q|\omega|^2$, and
\begin{equation}\label{eq:weissler-determinant}
 4\det\mathsf W_{p,q}(\omega)
 =(p-q|\omega|^2)^2-| (p-2)-(q-2)\omega^2|^2.
\end{equation}
Positive semidefiniteness is equivalent to the Weissler condition. For necessity,
take $a=0$ to get $|\omega|\le1$.

The set $A_{p,q}$ is the intersection of all the sets $\{\omega:Q_q(\omega v)\le Q_p(v)\}$,
hence is closed, convex and bounded.
The same quadratic-form representation also yields the monotonicity in the indices directly.
For duality,
the inequality can be rewritten as $\norm{\mathsf D_q^{1/2}\mathsf L_\omega\mathsf D_p^{-1/2}}_{2\to2}\le1$,
where $\mathsf D_s=\operatorname{diag}(s-1,1)$ and $\mathsf L_\omega$ denotes multiplication by the
complex number $\omega$;
transposing and using $\mathsf D_{s'}=\mathsf D_s^{-1}$ and
$\mathsf L_\omega^\top=\mathsf L_{\bar\omega}$ gives the duality relation.
One may also verify it directly from \eqref{eq:weissler-determinant}.

The symmetry properties and the duality of $\Omega_{p,q}$ follow from conjugation,
reflection and adjoint relations for $T_\omega$;
the monotonicity in the indices follows from the monotonicity of norms on a probability space.
Convexity and closedness follow from the convexity and continuity of the map $\omega\mapsto\norm{T_\omega}_{p\to q}$,
and boundedness from $\Omega_{p,q}\subseteq\D$. Finally, we prove the composition relations.
For finite indices, if $\omega_1\in A_{p,q}$ and $\omega_2\in A_{q,t}$, then
$$
Q_t(\omega_2\omega_1v)\le Q_q(\omega_1v)\le Q_p(v),
$$
so $\omega_1\omega_2\in A_{p,t}$. To include infinite indices, define the extended-real-valued form
$$
Q_\infty(v)=
\begin{cases}
(\Im v)^2,&\Re v=0,\\
+\infty,&\Re v\ne0.
\end{cases}
$$
The limit sets in Section~\ref{sec:endpoint-sets}
also satisfy $\omega\in A_{p,q}\Longleftrightarrow Q_q(\omega v)\le Q_p(v)$ for every $v\in\C$:
when $p=\infty$, only $v\in i\R$ imposes a restriction; when $q=\infty>p$, one must have $\omega=0$;
and the doubly infinite corner gives $\omega\in[-1,1]$.
Thus the same chain of inequalities covers all endpoints.
Here $Q_\infty$ only encodes the set limits and is not a classical Hessian of an endpoint norm.
If $\omega_1\in\Omega_{p,q}$ and $\omega_2\in\Omega_{q,t}$, then
$$
\norm{T_{\omega_1\omega_2}f}_{L^t(d\nu)}
=\norm{T_{\omega_2}T_{\omega_1}f}_{L^t(d\nu)}
\le\norm{T_{\omega_1}f}_{L^q(d\nu)}
\le\norm f_{L^p(d\nu)}.
$$
Constant functions are preserved, so $\omega_1\omega_2\in\Omega_{p,t}$.
The third inclusion follows because the unit disc is closed under multiplication.
\end{proof}

\begin{proposition}\label{prop:disk-inclusions}
If $p\le q$ or $(p-2)(q-2)\ge0$, then $A_{p,q}\subseteq\D$. If $q\le2\le p$,
then $\D\subseteq A_{p,q}$ and $\Omega_{p,q}=A_{p,q}\cap\D=\D$.
\end{proposition}
\begin{proof}
For $p\le q$ the conclusion follows at once from $p-q|\omega|^2\ge0$. If $p,q\le2$, then
$$
p-q|\omega|^2\ge|(2-q)\omega^2-(2-p)|
 \ge(2-q)|\omega|^2-(2-p),
$$
hence $2\ge2|\omega|^2$; the case $p,q\ge2$ follows by duality. Since $A_{2,2}=\D$,
the monotonicity in the indices gives $\D\subseteq A_{p,q}$ when $q\le2\le p$.
In that case $|\omega|\le1$ implies $\norm{T_\omega f}_q\le\norm{T_\omega f}_2\le\norm f_2\le\norm f_p$,
and $|\omega|\le1$ is a necessary condition.
\end{proof}

Along $\omega=R e^{i\varphi}$ the Weissler condition can be checked directly through
$\mathsf W_{p,q}(R e^{i\varphi})\succeq0$. In particular, when $p,q$ lie on the same side of $2$,
the squared boundary radius $R^2$ away from the coordinate axes is the smaller positive root of the quadratic
$$
(q-1)s^2-[p+q-2+(p-2)(q-2)\sin^2\varphi]s+(p-1)=0.
$$
The positive-semidefinite condition also singles out the branch of parameters containing the origin;
checking only the non-negativity of the determinant while ignoring the trace condition may introduce
branches that do not satisfy the Weissler condition.

\subsection{Special exponent cases}\label{sec:endpoint-sets}
To state the main theorem uniformly up to infinite indices,
for fixed finite $q\ge1$ we adopt the convention
$$
 A_{\infty,q}:=\overline{\bigcup_{p<\infty}A_{p,q}}
 =\{x+iy:x^2+(q-1)y^2\le1\},
$$
and for fixed finite $p\ge1$ the convention
$$
 A_{p,\infty}:=\bigcap_{q<\infty}A_{p,q}=\{0\}.
$$
At the doubly infinite corner we adopt the separate convention
$A_{\infty,\infty}:=\bigcap_{q<\infty}A_{\infty,q}=[-1,1]$.
This prescribes the order of the set limits;
no claim is made that any simultaneous approach to the doubly infinite corner gives the same limit.
The first formula follows from $Q_q(\omega v)\le Q_p(v)$,
or from the widths of the projections onto the real direction:
increasing $p$ in $\mathsf W_{p,q}$ only enlarges the first diagonal entry,
so the limit requires $\Re(\omega)^2+(q-1)\Im(\omega)^2\le1$.
The second formula follows directly from $p-q|\omega|^2\ge0$.

\begin{theorem}\label{thm:endpoints}
The contractive sets involving the endpoint $1$ or $\infty$ are as follows;
the remaining cases $p=2$ or $q=2$ are determined by the formulas below together with
Proposition~\ref{prop:disk-inclusions}:
$$
\begin{array}{c|c|l}
p&q&\Omega_{p,q}\\ \hline
1&1&[-1,1]\\
1&(1,\infty]&\{0\}\\
(1,\infty)&\infty&\{0\}\\
\infty&[1,2]&\D\\
\infty&(2,\infty)&\{x+iy:x^2+(q-1)y^2\le1\}\\
\infty&\infty&[-1,1]\\\relax
[2,\infty)&1&\D\\
(1,2)&1&\{x+iy:x^2+y^2/(p-1)\le1\}
\end{array}
$$
In addition,
$$
\Omega_{p,2}=\{|\omega|\le\min(1,\sqrt{p-1})\},\qquad
 \Omega_{2,q}=\{|\omega|\le\min(1,(q-1)^{-1/2})\},
$$
where at the endpoints these are interpreted as limits.
\end{theorem}
\begin{proof}
$\norm{M_\omega}_{1\to1}=|1+\omega|+|1-\omega|$ gives $\Omega_{1,1}=\Omega_{\infty,\infty}=[-1,1]$.
For $1<p<\infty$,
$$
\norm{M_\omega}_{p\to\infty}
 =(|1+\omega|^{p'}+|1-\omega|^{p'})^{1/p'}.
$$
Strict convexity shows that its minimum $2^{1/p'}$ is attained only at $\omega=0$.
Duality then gives $\Omega_{1,q}=\{0\}$.

It remains to prove the ellipse for $p=\infty$, $q>2$.
Convexity in the input reduces the $\ell^\infty$ unit ball to the points $(1,e^{i\vartheta})$.
Taking the second derivative at $\vartheta=0$ yields the necessary condition $(\Re\omega)^2+(q-1)(\Im\omega)^2\le1$.
Convexity in $\omega$ then shows that for sufficiency it is enough to check the boundary of the ellipse.
Write $v_0=|\omega|^2$ and $y_0=\Im\omega$; then $v_0+(q-2)y_0^2=1$.
After the half-angle substitution $h=\tan(\vartheta/2)$ the required estimate becomes
$$
(1+v_0h^2+2y_0h)^{q/2}
 +(1+v_0h^2-2y_0h)^{q/2}\le2(1+h^2)^{q/2}.
$$
For $q\ge4$, Lemma~\ref{thm:beckner} is applied with real exponent $q/2$, and
$$
(1+v_0h^2)^2+4(q/2-1)y_0^2h^2
 =1+2h^2+v_0^2h^4\le(1+h^2)^2,
$$
which gives the claim. For $2<q<4$, write $s_0=q/2$,
$v_1=\sqrt2\,y_0h$ and $m_0=2h^2(1-(q-1)y_0^2)\ge0$. After multiplying by $2^{s_0}$,
the two sides become
$$
((v_1+\sqrt2)^2+m_0)^{s_0}
 +((v_1-\sqrt2)^2+m_0)^{s_0}
 \le2(2+(q-1)v_1^2+m_0)^{s_0}.
$$
The case $m_0=0$ follows from the real-parameter two-point estimate.
The derivative in $m_0$ of the difference of the two sides is non-positive:
for the exponent $s_0-1\in(0,1)$ one uses concavity, and then $q-1>1$.
This proves sufficiency for the ellipse,
and the remaining entries follow from duality and from the results for $q\le2\le p$.
For $p=2$ or $q=2$, Lemma~\ref{thm:beckner}
together with a substitution in the phase gives the stated discs,
and necessity follows from the quadratic-form condition.
\end{proof}

Intersecting the extended sets above with $\D$ gives exactly the endpoint table. In particular,
for $1\le q<2$ the set $A_{\infty,q}$ is in general larger than $\D$;
the set extension at infinite indices should not be interpreted as a classical Hessian condition for
the full endpoint norm.

\subsection{Proof for \texorpdfstring{$p\le2\le q$}{p<=2<=q} and its geometric interpretation}
\begin{exproposition}[Weissler]\label{prop:crossing-two}
If $1<p\le2\le q<\infty$, then $\Omega_{p,q}=A_{p,q}$.
\end{exproposition}
This result is contained in Propositions 4 and 5 of Weissler~\cite{Weissler1979}.
The proof below follows the idea of Lemma 1 of Beckner~\cite{Beckner1975}:
Minkowski's inequality and the real-parameter two-point estimate give two quadratic-form bounds,
which are then compared.
\begin{proof}
For sufficiency it is enough to prove contractivity for $\omega\in A_{p,q}$. If $a=0$,
the claim follows immediately from $|\omega|\le1$. Otherwise, dividing both sides by $|a|$,
we may take $a=1$ and write $b=b_1+ib_2$, $\omega b=d_1+id_2$.
On the two-point probability space we denote the $L^s$ norm by $\|\cdot\|_s$. Since $q/2\ge1$,
Minkowski's inequality gives
\begin{align*}
 \|1+\omega b\varepsilon\|_q^2
 &=\|(1+d_1\varepsilon)^2+d_2^2\|_{q/2}\\
 &\le\|(1+d_1\varepsilon)^2\|_{q/2}+d_2^2\\
 &=\left(\frac{|1+d_1|^q+|1-d_1|^q}{2}\right)^{2/q}+d_2^2\\
 &\le1+(q-1)d_1^2+d_2^2=1+Q_q(\omega b),
\end{align*}
where the last step uses Lemma~\ref{thm:beckner}. On the other hand, since $0<p/2\le1$,
the reverse Minkowski inequality for non-negative functions gives
\begin{align*}
 \|1+b\varepsilon\|_p^2
 &=\|(1+b_1\varepsilon)^2+b_2^2\|_{p/2}\\
 &\ge\|(1+b_1\varepsilon)^2\|_{p/2}+b_2^2\\
 &=\left(\frac{|1+b_1|^p+|1-b_1|^p}{2}\right)^{2/p}+b_2^2\\
 &\ge1+(p-1)b_1^2+b_2^2=1+Q_p(b).
\end{align*}
By Proposition~\ref{prop:local-structure}, $Q_q(\omega b)\le Q_p(b)$,
so the two bounds yield the required contraction.
Necessity has already been proved by the local second variation.
\end{proof}
The geometric objects here are the unit balls of the norms and their linear images,
not ellipsoids in the usual sense: apart from the index $2$,
an $\ell^p$ ball is in general not a quadric.
What the proof above says concretely is that two quadratic-form bounds sandwich the input and output norms,
and that the local condition then compares these two quadratic forms.
This explains why second-order information suffices for $p\le2\le q$,
without appealing to an unquantified curvature analogy. For indices on the same side of $2$,
Weissler proved a stronger angle-by-angle comparison. When $2<p\le q<\infty$ and $q\ge3$,
Propositions~7 and~8 of \cite{Weissler1979} together give this comparison for each pair of angles,
and the two-point inequality follows.
A remark on p.~117 of that paper notes that for every $2<q<3$ the monotonicity inequality of
Proposition~7 fails for some angles, so the angle-by-angle argument breaks down. In the case $p=q$,
Lemma~2.4 of \cite{IvanisviliNazarov2022}
proves further that if an angular weight function satisfies both the angle-by-angle comparison and
the corresponding monotonicity, then it must be a constant multiple of the weight used by Weissler.
Hence for $p=q\in(2,3)$ this method cannot be repaired,
and that pointwise proof cannot be used verbatim for all indices on the same side of $2$.

\section{Proof of the main theorem for \texorpdfstring{$1<p,q<2$}{1<p,q<2}}\label{sec:sameside}
Fix $1<p,q<2$.
In this section we first restrict the maximum to the fourth-quadrant sector in polar coordinates,
and then turn the stationary-point equations into a ridge-line equation and a coupling-line equation.
A hyperbolic change of variables shows that inside the candidate region for the maximum the two
lines meet only at $z=1$,
so that the original stationary system has $z=1$ as its only solution there.

\subsection{The candidate region for the maximum in polar coordinates}
First take $\omega$ in the first quadrant and in the strict interior of the Weissler region.
Proposition~\ref{prop:disk-inclusions} gives $|\omega|<1$. Let
$$
c=\frac{1-\omega}{1+\omega}=\rho e^{-i\gamma},
 \qquad 0<\rho<1,\quad0<\gamma<\frac\pi2.
$$
Since
$$
 M_\omega=(1+\omega)\mathsf C_c,\qquad
 \mathsf C_c=\begin{pmatrix}1&c\\c&1\end{pmatrix},
$$
the two norm ratios differ only by the input-independent positive factor $|1+\omega|$,
so the extremal points coincide.
We therefore study only the extremal problem for the circulant matrix $\mathsf C_c$.
For $\vect z=(1,z)^\top$ define the normalized ratio
$$
 \mathscr R(z):=\frac{2^{1/p-1/q}}{|1+c|}\RR((1,z)^\top;\mathsf C_c).
$$
Using $(1+c)(1+\omega)=2$ and \eqref{eq:matrix-two-point},
$\mathscr R(z)=2^{-1-1/q+1/p}\RR((1,z)^\top;M_\omega)$, and $\mathscr R(1)=1$.
Swapping the two coordinates shows that $\mathscr R(z)=\mathscr R(1/z)$,
with the value at $z=\infty$ defined by a limit. By homogeneity,
$$
 \frac{\norm{\mathsf C_c(1,z)^\top}_q}{\norm{(1,z)^\top}_p}
 =\frac{\norm{\mathsf C_c(1/z,1)^\top}_q}{\norm{(1/z,1)^\top}_p}.
$$
Since $z=\infty$ corresponds to the input direction $(0,1)^\top$,
including it fills in the direction missing when inputs are written as $(1,z)^\top$.
Hence $\sup_z\mathscr R(z)=\norm{T_\omega}_{p\to q}$,
the supremum being taken over $z\in\C\cup\{\infty\}$.
Writing $z=re^{i\theta}$ we get $\mathsf C_c(1,z)^\top=(1+cz,\,c+z)^\top$,
whose two components have squared moduli
$$
 U(r,\theta)=|1+cz|^2=1+\rho^2r^2+2\rho r\cos(\theta-\gamma),\qquad
 V(r,\theta)=|c+z|^2=\rho^2+r^2+2\rho r\cos(\theta+\gamma).
$$
The denominator $\norm{(1,z)^\top}_p$ depends only on $r$,
so for fixed $r$ it suffices to maximize $\mathscr S_r(\theta)=U^{q/2}+V^{q/2}$.

\begin{lemma}[The candidate sector]\label{lem:sector}
For every $0<r<1$, every maximizer on the circle $|z|=r$ lies in $-\gamma<\theta<0$;
for $r=1$ the unique maximum on that circle is $z=1$.
The point $z=0$ is not a local maximum of $\mathscr R$.
Consequently the global maximum may be sought in $\{re^{i\theta}:0<r\le1,\ -\gamma\le\theta\le0\}$.
\end{lemma}
\begin{proof}
Where $U,V>0$,
$$
 \mathscr S_r'(\theta)
 =q\rho r\{U^{(q-2)/2}\sin(\gamma-\theta)
             -V^{(q-2)/2}\sin(\gamma+\theta)\}.
$$
This derivative is negative on $[\gamma,\pi-\gamma]$ and positive on $[-\pi+\gamma,-\gamma]$.
A zero of $V$ can occur only at $r=\rho$, $\theta=\pi-\gamma$; since $q>1$,
the term $V^{q/2}$ is differentiable there with vanishing derivative,
so the comparison on those closed intervals is unaffected.

A point of the left sector is written as $\theta_1=\pi+\psi$ with $|\psi|<\gamma$.
If $\cos(\psi-\gamma)$ and $\cos(\psi+\gamma)$ are both non-negative, take $\theta_0=\psi$;
then $U(\theta_0)\ge U(\theta_1)$ and $V(\theta_0)\ge V(\theta_1)$. If $\cos(\psi-\gamma)<0$,
take $\theta_0=2\gamma-\pi-\psi\in(-\gamma,\gamma)$; then
$$
U(\theta_0)=U(\theta_1),\qquad
 V(\theta_0)-V(\theta_1)=-4\rho r\sin(2\gamma)\sin(\psi-\gamma)>0.
$$
If the other cosine is negative, take $\theta_0=\pi-2\gamma-\psi$ and argue symmetrically.
The two cosines cannot both be negative, so only the right-hand sector remains.

For $0<\theta<\gamma$, write $m_r=1+\rho^2r^2$,
$n_r=\rho^2+r^2$ and $d_\pm=2\rho r\cos(\gamma\mp\theta)$. Then $m_r>n_r$ and $d_+>d_-$.
Let $s_q=q/2\in(0,1)$. The function $(h+d_+)^{s_q}-(h+d_-)^{s_q}$ is strictly decreasing in $h$,
hence
$$
 \mathscr S_r(-\theta)>\mathscr S_r(\theta)\quad(0<r<1).
$$
This restricts the maximum to the fourth quadrant.
The angular derivatives at the ends of the sector point inward, and $\mathscr S_r'(0)<0$,
so for $0<r<1$ the maximum lies in the open sector. For $r=1$,
$U+V=2(1+\rho^2)+4\rho\cos\gamma\cos\theta$ has its unique maximum at $\theta=0$.
Strict concavity gives $U^{s_q}+V^{s_q}\le2((U+V)/2)^{s_q}$, and at $\theta=0$ we have $U=V$,
so equality holds there.

Although this subsection uses polar coordinates,
$\theta$ is not a valid coordinate at the origin $z=0$.
We therefore pass to directional derivatives in rectangular coordinates:
write $z=x+iy$ and take a direction $h\in\C$.
The first derivative of the radial denominator vanishes,
while the first variation of the output sum equals, up to a positive factor,
$$
 \Re\bigl((c+\rho^{q-2}\bar c)h\bigr).
$$
Taking $h=1$ gives
$$
 \Re(c+\rho^{q-2}\bar c)
 =\rho(1+\rho^{q-2})\cos\gamma>0.
$$
Hence the origin is not a stationary point, and therefore not a local maximum.
\end{proof}

\subsection{Stationary-point equations and the ridge--coupling system}
Inside the candidate sector we have $U,V>0$. Let
$$
 J(r,\theta)=\frac1q\log(U^{q/2}+V^{q/2})
              -\frac1p\log(1+r^p).
$$
Differentiating directly gives the stationary-point equations
\begin{align}
 U^{(q-2)/2}\sin(\gamma-\theta)
 &=V^{(q-2)/2}\sin(\gamma+\theta),\label{eq:angular-stationarity}\\
 \frac{U^{(q-2)/2}(\rho^2r+\rho\cos(\theta-\gamma))
       +V^{(q-2)/2}(r+\rho\cos(\theta+\gamma))}
      {U^{q/2}+V^{q/2}}
 &=\frac{r^{p-1}}{1+r^p}.\label{eq:radial-stationarity}
\end{align}
Substituting the ratio given by \eqref{eq:angular-stationarity} into \eqref{eq:radial-stationarity}
eliminates the non-integer powers from both numerator and denominator at once.
The resulting coupling equation is
\begin{equation}\label{eq:polar-coupling}
 \frac{r[\rho^2\sin(\gamma+\theta)+\sin(\gamma-\theta)]
          +\rho\sin(2\gamma)}
      {(1+\rho^2r^2)\sin(\gamma+\theta)
          +(\rho^2+r^2)\sin(\gamma-\theta)+2\rho r\sin(2\gamma)}
 =\frac{r^{p-1}}{1+r^p}.
\end{equation}
By Lemma~\ref{lem:sector},
the maximizing point on each circle $|z|=r$ satisfies the angular equation,
and Lemma~\ref{lem:branches} will show that it is the unique solution in the sector;
the curve formed by these maximizing points is called the ridge.
The new equation combines the two stationarity conditions;
the curve it defines is called the coupling line.
Inside the candidate sector all denominators are strictly positive,
so the original stationary system and the system ``ridge equation $+$ coupling equation'' have the same solutions.

\subsection{Hyperbolic description and existence and uniqueness of the curves}
Now put
$$
 \xi=-\log r,\quad
 \alpha=\frac{2-p}{p},\quad \beta=\frac{2-q}{q},\quad
 \tau=\frac{\xi}{1+\alpha}=\frac{p\xi}{2},
 \qquad 0<\alpha,\beta<1.
$$
Also write
$$
 \sigma=\frac{2\rho}{1+\rho^2},\quad
 \delta=\frac{1-\rho^2}{1+\rho^2},\quad C=\cos\gamma,\quad S=\sin\gamma.
$$
Thus $\sigma^2+\delta^2=C^2+S^2=1$, and all these quantities are strictly positive.
To avoid a clash with the original squared moduli $U,V$, define
$$
\begin{aligned}
 A(\xi,\theta)&=e^\xi+\rho^2e^{-\xi}+2\rho\cos(\theta-\gamma)=U/r,\\
 B(\xi,\theta)&=\rho^2e^\xi+e^{-\xi}+2\rho\cos(\theta+\gamma)=V/r.
\end{aligned}
$$
The logarithm of the normalized ratio is exactly
$$
 \Phi(\xi,\theta):=\log\mathscr R(e^{-\xi+i\theta})
 =\frac1q\log\frac{A^{q/2}+B^{q/2}}2
 -\frac1p\log\cosh\frac{p\xi}{2}-\log|1+c|.
$$
In particular, $\Phi(0,0)=0$. Let
$$
 \mathscr U=\cosh\xi+\sigma C\cos\theta,\qquad
 \mathscr V=\delta\sinh\xi+\sigma S\sin\theta,\qquad
 X=\mathscr V/\mathscr U.
$$
Then $A=(1+\rho^2)(\mathscr U+\mathscr V)$ and $B=(1+\rho^2)(\mathscr U-\mathscr V)$.
The ridge equation and the coupling equation become respectively
\begin{align}
 G(\xi,\theta)&:=\frac{2\beta}{1+\beta}\arctanh X
             +2\arctanh\left(\frac CS\tan\theta\right)=0,\notag
\\
 h(\tau,\theta)&:=S\cos\theta\sinh(\alpha\tau)
       +\delta C\sin\theta\cosh(\alpha\tau)
       -\sigma SC\sinh\tau=0.\label{eq:coupling-h}
\end{align}
In what follows $\theta_C$ is regarded as a function of $\xi$,
written $\theta_C((1+\alpha)\tau)$ in the parameter $\tau$.

\begin{lemma}[A single branch for the ridge and the coupling line]\label{lem:branches}
For every $\xi>0$ there is a unique ridge point $\theta_R(\xi)\in(-\gamma,0)$,
and $\theta_R$ is a real-analytic function of $\xi$. If $\alpha\le\sigma C$,
the coupling line does not enter this sector. If $\alpha>\sigma C$,
there is a unique $\tau_*>0$ such that
$$
 \frac{\sinh(\alpha\tau_*)}{\sinh\tau_*}=\sigma C.
$$
A coupling-line branch exists inside the sector exactly for $0<\tau<\tau_*$.
It is unique and real analytic, and its two ends tend to $(0,0)$ and $(\tau_*,0)$ respectively.
\end{lemma}
\begin{proof}
For $-\gamma<\theta<0$,
$$
 X_\theta=\frac{\sigma}{\mathscr U^2}
 [S\cos\theta\cosh\xi+\delta C\sin\theta\sinh\xi+\sigma SC]>0,
$$
because $C|\sin\theta|<S\cos\theta$ and $\cosh\xi-\delta\sinh\xi>0$. Hence $G_\theta>0$,
while $\lim_{\theta\downarrow-\gamma}G(\xi,\theta)=-\infty$ and $G(\xi,0)>0$.
The implicit function theorem gives existence, uniqueness and real analyticity of the ridge.

On the other hand,
$$
 h_\theta=-S\sin\theta\sinh(\alpha\tau)
           +\delta C\cos\theta\cosh(\alpha\tau)>0.
$$
At the left end $h(\tau,-\gamma)<0$. To see this strict sign, let $y=\alpha\tau<\tau$.
Since $\delta+\sigma>1$, $\delta\cosh y+\sigma\sinh\tau >(\delta+\sigma)\sinh y>\sinh y$.
At the right end $h(\tau,0)=S[\sinh(\alpha\tau)-\sigma C\sinh\tau]$.
The function $\sinh(\alpha\tau)/\sinh\tau$ decreases strictly from $\alpha$ to zero,
because $v\coth v$ is strictly increasing. This gives the precise interval of existence.
At $\tau=0$ we have $h_\theta=\delta C>0$, so the branch extends to the origin.
\end{proof}

\subsection{The initial coefficient in the strict Weissler interior}
First rewrite the Weissler condition in the present coordinates. Write
$$
 \mathcal W:=\sigma(C^2-\alpha\beta)+(\beta-\alpha)C.
$$
\begin{lemma}[The Cayley form of the Weissler condition]\label{lem:weissler-cayley}
Let $1<p,q<2$, $0<\rho<1$, $0<\gamma<\pi/2$, so that $\omega=(1-c)/(1+c)$ satisfies $|\omega|<1$,
$\Re\omega>0$ and $\Im\omega>0$. Then
\begin{equation}\label{eq:weissler-cayley}
(p-q|\omega|^2)^2-\big|(p-2)-(q-2)\omega^2\big|^2
=\frac{4pq\sigma}{(1+\sigma C)^2}\,\mathcal W .
\end{equation}
Moreover,
$\mathcal W>0$ if and only if $|(p-2)-(q-2)\omega^2|<p-q|\omega|^2$ (the strict Weissler interior),
and $\mathcal W=0$ if and only if $|(p-2)-(q-2)\omega^2|=p-q|\omega|^2$ (the off-axis Weissler boundary).
\end{lemma}
\begin{proof}
Since $|1\pm c|^2=1+\rho^2\pm2\rho C=(1+\rho^2)(1\pm\sigma C)$,
$$
 |\omega|^2=\frac{1-\sigma C}{1+\sigma C}<1,\qquad
 p-q|\omega|^2=\frac{(p-q)+(p+q)\sigma C}{1+\sigma C}.
$$
Also $(p-2)(1+c)^2-(q-2)(1-c)^2=(p-q)(1+c^2)+2(p+q-4)c$,
while $c+c^{-1}=(\rho+\rho^{-1})C+i(\rho^{-1}-\rho)S=2\sigma^{-1}(C+i\delta S)$.
Factoring out the quantity $2c/\sigma$, whose modulus is $1+\rho^2$, and then dividing by $|1+c|^2$,
gives
$$
 \big|(p-2)-(q-2)\omega^2\big|
 =\frac{\big|(p-q)(C+i\delta S)+(p+q-4)\sigma\big|}{1+\sigma C}.
$$
Hence the left-hand side of \eqref{eq:weissler-cayley}, multiplied by $(1+\sigma C)^2$, equals
$$
 [(p-q)+(p+q)\sigma C]^2-[(p-q)C+(p+q-4)\sigma]^2-(p-q)^2\delta^2S^2.
$$
Expanding with $1-C^2-\delta^2S^2=\sigma^2S^2$ and $(p-q)^2-(p+q-4)^2=-4(p-2)(q-2)$, it reduces to
$$
 \sigma^2[4pqC^2-4(p-2)(q-2)]+8(p-q)\sigma C .
$$
Using $pq\alpha\beta=(p-2)(q-2)$ and $pq(\beta-\alpha)=2(p-q)$,
this is precisely $4pq\sigma\mathcal W$.

The identity only compares squares, so one must also rule out $p-q|\omega|^2\le0$.
In that case the reverse triangle inequality and $p,q<2$ give
$$
 \big|(p-2)-(q-2)\omega^2\big|\ge(2-p)-(2-q)|\omega|^2>q|\omega|^2-p\ge0,
$$
the middle step following from the difference $2(1-|\omega|^2)>0$ of the two sides.
Hence the left-hand side of \eqref{eq:weissler-cayley} is strictly negative and $\mathcal W<0$.
Therefore $\mathcal W\ge0$ forces $p-q|\omega|^2>0$,
and the two cases are then read off from the sign of the left-hand side of \eqref{eq:weissler-cayley}.
\end{proof}

\begin{lemma}\label{lem:initial-separation}
Suppose $\omega$ lies in the strict Weissler interior, that is, $\mathcal W>0$,
and that the coupling line exists.
Then along that line $G(\xi,\theta_C(\xi))=c_1\xi+O(\xi^3)$ with $c_1>0$.
\end{lemma}
\begin{proof}

Along the coupling line write $\theta_C(\xi)=k_1\xi+O(\xi^3)$.
Substituting this into the first-order term of $h=0$ gives
$$
 k_1 =-\frac{S(\alpha -\sigma C)}{(1+\alpha )\delta C}.
$$
Along the coupling line
$$
 \mathscr U=\mathscr U_0+\mathscr U_2\xi ^2+O(\xi ^4),\qquad \mathscr V=\mathscr V_1\xi +O(\xi ^3),
$$
where $\mathscr U_0=1+\sigma C$ and $\mathscr V_1=\delta+\sigma Sk_1$. Hence
$$
 G(\xi ,\theta_C(\xi ))=c_1\xi +O(\xi ^3),
$$
and
$$
 c_1=2\left(\frac{\beta }{1+\beta }\frac{\mathscr V_1}{\mathscr U_0}+\frac{Ck_1 }{S}\right)
 =\frac{2\mathcal W}{(1+\alpha )(1+\beta )C\delta}.
$$
Since $\mathcal W>0$, we have $c_1>0$, hence
\begin{equation}
 G(\xi ,\theta_C(\xi ))>0
 \quad\text{for all sufficiently small }\xi >0.
 \label{eq:initial-separation}
\end{equation}
On the boundary $\mathcal W=0$ we have $c_1=0$, and a direct local proof would require $c_3>0$;
see Appendix~\ref{app:cubic}.
The main text instead treats the boundary by the continuity of the curve family in
Section~\ref{sec:boundary-continuation}.
\end{proof}

\subsection{The ridge--coupling system in hyperbolic coordinates}
Throughout what follows we still have
$$
 1<p,q<2,\qquad 0<\alpha,\beta,\rho,\sigma,\delta,C,S<1,
 \qquad \sigma^2+\delta^2=C^2+S^2=1.
$$
Along the branch of the coupling line inside the fourth-quadrant sector,
$\tau>0$ and $-\gamma<\theta<0$. Define
$$
 w=-\frac CS\tan\theta\in(0,1),\qquad
 t=\tanh\tau\in(0,1),\qquad
 u=\tanh(\alpha\tau)\in(0,1).
$$
The range of $w$ comes from $-\tan\gamma<\tan\theta<0$. Since $\sin\theta=-(S/C)w\cos\theta$,
the coupling equation $h=0$ is equivalent to
\begin{equation}\label{eq:coupling-w}
 \sinh(\alpha\tau)-\delta w\cosh(\alpha\tau)
 =\frac{\sigma C}{\cos\theta}\sinh\tau>0.
\end{equation}
Because $\cos\theta>0$ in the sector, dividing by $\cosh(\alpha\tau)>0$ gives $u-\delta w>0$.

From $\mathscr U\pm\mathscr V>0$ we get $\mathscr U>0$ and $|X|<1$. Define
$$
 \zeta=\frac{X-w}{1-Xw}.
$$
Here $1-Xw>0$, and
$$
 1-\zeta^2=\frac{(1-X^2)(1-w^2)}{(1-Xw)^2}>0,
$$
so $-1<\zeta<1$. This is precisely the shape of the subtraction formula for hyperbolic tangents.
Next we use the coupling equation to eliminate the angle,
expressing $\zeta$ as a rational function of $t,u,w$.
A direct substitution in $\mathscr U,\mathscr V$ gives
\begin{align*}
 \mathscr V-w\mathscr U
 &=\delta\sinh\xi-w\cosh\xi-\frac{\sigma w\cos\theta}{C},\\
 \mathscr U-w\mathscr V
 &=\cosh\xi-\delta w\sinh\xi+\frac{\sigma C}{\cos\theta}.
\end{align*}
We use \eqref{eq:coupling-w} in the second line;
in the last term of the first line we make the same substitution via
$\sigma w\cos\theta/C=\sigma^2w/(\sigma C/\cos\theta)$. Then, with $\xi=(1+\alpha)\tau$,
$$
 \cosh\xi=\cosh\tau\cosh(\alpha\tau)(1+tu),\qquad
 \sinh\xi=\cosh\tau\cosh(\alpha\tau)(t+u).
$$
Multiplying both expressions by the positive number $t(u-\delta w)/[\cosh\tau\cosh(\alpha\tau)]$ and
homogenizing with $\cosh^{-2}\tau=1-t^2$ and $\cosh^{-2}(\alpha\tau)=1-u^2$ gives
$$
 \zeta=
 \frac{t(u-\delta w)[\delta(t+u)-w(1+tu)]
       -t^2w(1-\delta^2)(1-u^2)}
      {t(u-\delta w)[1+tu-\delta w(t+u)]
       +(u-\delta w)^2(1-t^2)}.
$$
After factoring out $t$, the numerator is linear in $t$, and its linear coefficient satisfies
$$
 (u-\delta w)(\delta-wu)-w(1-\delta^2)(1-u^2)
 =(\delta u-w)(1-\delta uw).
$$
Hence the numerator equals $t(\delta u-w)L$, where
$$
 L=u-\delta w+t(1-\delta uw)>0.
$$
After factoring $u-\delta w$ out of the denominator and using
$$
 t[1+tu-\delta w(t+u)]+(u-\delta w)(1-t^2)
 =u-\delta w+t(1-\delta uw)=L
$$
we obtain $(u-\delta w)L$. By the positivity already proved, the common factor may be cancelled,
and so
\begin{equation}\label{eq:zeta-on-coupling}
 \zeta=t\frac{\delta u-w}{u-\delta w}.
\end{equation}
Since $|X|,|\zeta|,w<1$,
$$
 \operatorname{arctanh}X
 =\operatorname{arctanh}\zeta+\operatorname{arctanh}w.
$$
Hence on the whole coupling line
\begin{equation}\label{eq:ridge-residual}
 G=\frac{2}{1+\beta}\mathcal F,\qquad
 \mathcal F=\beta\operatorname{arctanh}\zeta-\operatorname{arctanh}w.
\end{equation}
So far we have not assumed $G=0$;
the intersection of the ridge with the coupling line is exactly the place where $\mathcal F=0$ on that line.

\subsection{Assuming an intersection: the intersection identities}
Suppose there is an intersection of the ridge and the coupling line inside the sector.
By \eqref{eq:ridge-residual},
$$
 \beta\operatorname{arctanh}\zeta=\operatorname{arctanh}w>0,
$$
so $\zeta>0$. Now define
$$
 \eta=\operatorname{arctanh}\zeta>0,\qquad
 \zeta=\tanh\eta,\qquad w=\tanh(\beta\eta).
$$
Writing \eqref{eq:zeta-on-coupling}
as $\zeta(u-\delta w)=t(\delta u-w)$ and solving for $\delta$ gives
\begin{equation}\label{eq:intersection-delta}
 \delta=\frac{tw+u\zeta}{tu+w\zeta},\qquad tu+w\zeta>0.
\end{equation}
Therefore
$$
 u-\delta w=\frac{t(u^2-w^2)}{tu+w\zeta}>0.
$$
The positivity of the left-hand side comes from the coupling equation \eqref{eq:coupling-w},
so $u>w$. From
$$
 \sigma^2=1-\delta^2
 =\frac{(u^2-w^2)(t^2-\zeta^2)}{(tu+w\zeta)^2}>0
$$
we then deduce $t>\zeta$. Thus at an intersection point
$$
 0<w<u<1,\qquad 0<\zeta<t<1,\qquad
 \alpha\tau>\beta\eta>0,\qquad \tau>\eta.
$$
Moreover $\delta u-w=(\zeta/t)(u-\delta w)>0$.

To find $C^2$, square \eqref{eq:coupling-w} and use $C^2/\cos^2\theta=C^2+(1-C^2)w^2$; this gives
\begin{equation}\label{eq:squared-coupling}
 (u-\delta w)^2(1-t^2)
 =\sigma^2t^2(1-u^2)[C^2+(1-C^2)w^2].
\end{equation}
This squared relation holds along the whole coupling line for fixed kernel parameters.
We now substitute the above expressions for $u-\delta w$ and $\sigma^2$ only at the assumed intersection point.
Since $u>w$ and $t>\zeta$, the factors that are cancelled are non-zero, and we get
$$
 C^2+(1-C^2)w^2
 =\frac{(u^2-w^2)(1-t^2)}{(1-u^2)(t^2-\zeta^2)}.
$$
Solving for $C^2$ and grouping the terms with the help of $1-t^2=(\zeta^2-t^2)+(1-\zeta^2)$ gives
\begin{equation}\label{eq:intersection-cosine}
 C^2=
 \frac{\dfrac{u^2(1-t^2)}{1-u^2}
       -\dfrac{w^2(1-\zeta^2)}{1-w^2}}
      {t^2-\zeta^2}.
\end{equation}
In hyperbolic functions this is equivalent to
\begin{equation}\label{eq:intersection-cosine-squares}
 C^2=
 \frac{\sinh^2(\alpha\tau)\cosh^2\eta
       -\sinh^2(\beta\eta)\cosh^2\tau}
      {\cosh^2\tau-\cosh^2\eta}.
\end{equation}
Define $\Lambda$ by
\begin{equation}\label{eq:intersection-sine}
 S^2=\frac{\Lambda}{\cosh^2\tau-\cosh^2\eta},\qquad
 0<\Lambda<\cosh^2\tau-\cosh^2\eta.
\end{equation}
Here $\Lambda$ satisfies the identity
$$
 \Lambda=\cosh^2\tau\cosh^2(\beta\eta)
         -\cosh^2(\alpha\tau)\cosh^2\eta.
$$
The stated range comes from $0<S^2<1$ and $\tau>\eta$.
This is a constraint that the intersection variables must obey;
one may not treat $\tau$ and $\eta$ as fully independent variables when determining signs.

The same $S^2$ can also be written in terms of $t,u,w,\zeta$ as
\begin{equation}\label{eq:intersection-sine-rational}
S^2=
\frac{(t^2-\zeta^2)(1-w^2)-(u^2-w^2)(1-\zeta^2)}
     {(1-u^2)(1-w^2)(t^2-\zeta^2)}.
\end{equation}

\subsection{The derivative at an intersection: \texorpdfstring{$\mathcal F'=\mathcal K \mathcal N$}{F'=K N}}
We differentiate $\mathcal F$ along the coupling line with respect to the parameter $\tau$.
First we compute $w'$ and $\zeta'$ on the coupling line; then, at the assumed intersection point,
we eliminate variables using the intersection identities.
Fixing $\delta,\sigma,C,S$ and differentiating \eqref{eq:squared-coupling} implicitly gives
\begin{equation}\label{eq:coupling-derivative}
 w'=
 \frac{(1-t^2)(u-\delta w)
       [\alpha(1-uw\delta)t-(u-w\delta)]}
      {t[\delta(u-\delta w)(1-t^2)+\sigma^2S^2t^2w(1-u^2)]}.
\end{equation}
Here the denominator is strictly positive. Differentiating \eqref{eq:zeta-on-coupling}
and using $t'=1-t^2$, $u'=\alpha(1-u^2)$ gives
\begin{equation}\label{eq:zeta-derivative}
 \zeta'=
 \frac{(1-t^2)(\delta u-w)(u-\delta w)
       +t\alpha(1-u^2)\sigma^2w-t\sigma^2uw'}
      {(u-\delta w)^2}.
\end{equation}
Both formulas hold along the coupling line and yield
$$
 \mathcal F'=\frac{\beta\zeta'}{1-\zeta^2}-\frac{w'}{1-w^2}.
$$
In what follows we eliminate variables at the assumed intersection point.
The strict inequalities of the preceding subsection guarantee that all denominators used are
non-zero there and in a neighbourhood of it.

We substitute $\delta$ from \eqref{eq:intersection-delta},
the expression for $\sigma^2$ found above, and $S^2$ from \eqref{eq:intersection-sine-rational}
into \eqref{eq:coupling-derivative}.
Define the real quantity $A_0$ and the positive denominator $\Delta$ by
\begin{align*}
 A_0&=\alpha[tu(1-w^2)+w\zeta(1-u^2)]-(u^2-w^2),\\
 \Delta&=tw(1-u^2)(1-\zeta^2)+u\zeta(1-t^2)(1-w^2)>0.
\end{align*}
Cancelling the positive common factor gives
$$
 w'=\frac{(1-t^2)(1-w^2)A_0}{\Delta}.
$$
Substituting this into \eqref{eq:zeta-derivative} gives
$$
 \zeta'=\frac{(1-t^2)\zeta}{t}
       +\frac{t^2-\zeta^2}{t(u^2-w^2)\Delta}C_0,
$$
where the real quantity $C_0$ satisfies
\begin{align*}
 C_0&=\alpha(1-u^2)w\Delta-u(1-t^2)(1-w^2)A_0\\
 &=\alpha tw^2(1-u^2)^2(1-\zeta^2)
  -\alpha tu^2(1-t^2)(1-w^2)^2\\
 &\quad+u(1-t^2)(1-w^2)(u^2-w^2).
\end{align*}
Hence
$$
 \mathcal F'=\frac{\mathcal M}{t(u^2-w^2)\Delta(1-\zeta^2)},
$$
where
\begin{align*}
 \mathcal M={}&\beta(1-t^2)\zeta(u^2-w^2)\Delta
             +\beta(t^2-\zeta^2)C_0\\
 &-t(1-t^2)(u^2-w^2)A_0(1-\zeta^2).
\end{align*}
We collect this into three groups: those free of $\alpha,\beta$,
those containing only one of the two parameters, and those containing $\alpha\beta$.
The two terms of the middle group have the same remaining factor,
and combining them produces $\beta-\alpha$, so that
\begin{align*}
 \mathcal M={}&t(1-t^2)(1-\zeta^2)(u^2-w^2)^2\\
 &+t(\beta-\alpha)(1-t^2)(1-\zeta^2)(u^2-w^2)
  [tu(1-w^2)+w\zeta(1-u^2)]\\
 &+\alpha\beta t(t^2-\zeta^2)
  [w^2(1-\zeta^2)(1-u^2)^2-u^2(1-t^2)(1-w^2)^2].
\end{align*}
We now factor out the positive quantity
$$
 \mathcal K=
 \frac{(1-t^2)(1-u^2)^2(1-w^2)^2}{(u^2-w^2)\Delta}>0.
$$
To express the remaining numerator, define three positive quantities at the intersection point:
\begin{align*}
 P&=\tanh\tau\,\sinh(\alpha\tau)\cosh(\alpha\tau)>0,\\
 Q&=\tanh\eta\,\sinh(\beta\eta)\cosh(\beta\eta)>0,\\
 D&=\cosh^2(\alpha\tau)-\cosh^2(\beta\eta)>0.
\end{align*}
Their relation to the lower-case variables is
$$
 P=\frac{tu}{1-u^2},\qquad Q=\frac{\zeta w}{1-w^2},\qquad
 D=\frac{u^2-w^2}{(1-u^2)(1-w^2)}.
$$
Substituting term by term gives
\begin{equation}\label{eq:derivative-factorization}
 \mathcal F'=\mathcal K \mathcal N,
\end{equation}
where
\begin{equation}\label{eq:N-definition}
\begin{aligned}
 \mathcal N={}&D^2+(\beta-\alpha)(P+Q)D\\
 &+\alpha\beta(\cosh^2\tau-\cosh^2\eta)
  \left(\frac{Q^2}{\sinh^2\eta}-\frac{P^2}{\sinh^2\tau}\right).
\end{aligned}
\end{equation}
Because $0<\zeta<t<1$, $0<w<u<1$ and $\Delta>0$,
the above factorization and cancellation are legitimate, and
\begin{equation}\label{eq:prefactor-positivity}
 \mathcal K>0.
\end{equation}

\subsection{Strict positivity of the numerator}
\begin{proposition}\label{lem:N-positive}
Every assumed intersection inside the sector satisfies $\mathcal N>0$ in \eqref{eq:N-definition}.
This criterion does not use the Weissler condition $\mathcal W\ge0$.
\end{proposition}
We prove the proposition for the two possible orderings of the exponents.

\paragraph{Case one: $\alpha\le\beta$, that is, $p\ge q$.} Let
$$
 \chi=\frac{\sinh^2\eta\,P}{\sinh^2\tau\,Q}>0,\qquad \chi
 =\frac{\sinh(2\alpha \tau)/\sinh(2\tau)}
 {\sinh(2\beta \eta)/\sinh(2\eta)}.
$$
Using
$$
 \frac{\sinh^2(\alpha\tau)\cosh^2(\alpha\tau)}{\cosh^2\tau}
 =\frac{P^2}{\sinh^2\tau},\qquad
 \frac{\sinh^2(\beta\eta)\cosh^2(\beta\eta)}{\cosh^2\eta}
 =\frac{Q^2}{\sinh^2\eta},
$$
one can decompose exactly as
\begin{equation}
 \mathcal N=(D-\alpha P+\beta Q)(D+\beta P-\alpha Q)
 +\alpha \beta PQ\left(\chi +\frac1\chi -\frac \alpha \beta -\frac \beta \alpha \right).
 \label{eq:N-product}
\end{equation}
For $0<s<1$ and $v>0$ define
$$
 \Psi_s(v)=\sinh^2v-s\tanh(v/s)\sinh v\cosh v.
$$
The following derivatives show its monotonicity:
$\Psi_s(v)$ is strictly decreasing in $s$ and strictly increasing in $v$. Let $y_1=v/s>0$; then
$$
 \partial_s[s\tanh(v/s)]=\tanh y_1-y_1\sech^2y_1>0,
$$
and
$$
 \partial_v\Psi_s(v)=\frac{1+\tanh^2(v/s)}2\cosh(2v)
 [\tanh(2v)-s\tanh(2v/s)]>0.
$$
The latter uses the strict concavity of $\tanh$.
From $\alpha\tau>\beta\eta$ and $\alpha\le\beta$ we obtain
$$
 D-\alpha P+\beta Q=\Psi_\alpha (\alpha \tau)-\Psi_\beta (\beta \eta)>0.
$$
Moreover $\tau>\eta$ and $\alpha \tau>\beta \eta$ imply $P>Q>0$, hence
$$
 D+\beta P-\alpha Q=D+\beta (P-Q)+(\beta -\alpha )Q>0.
$$
For $0<s<1$ and $v>0$ the function
$$
 R_s(v)=\frac{\sinh(2sv)}{s\sinh(2v)}
$$
satisfies
$$
 \partial_v\log R_s(v)=2s\coth(2sv)-2\coth(2v)<0,\qquad
 \partial_s\log R_s(v)=2v\coth(2sv)-\frac1s>0.
$$
These come respectively from the strict increase of $x\coth x$ and from $x\coth x>1$ for $x>0$.
Since $\tau>\eta$ and $\alpha\le\beta$, it follows that
$$
 0<\chi <\frac \alpha \beta \le1,
$$
and $\chi +\chi ^{-1}$ is strictly decreasing for $0<\chi <1$,
so the remainder is also strictly positive:
\begin{equation}
 \chi +\frac1\chi -\frac \alpha \beta -\frac \beta \alpha >0.
 \label{eq:remainder-positive}
\end{equation}
From \eqref{eq:N-product}--\eqref{eq:remainder-positive} we get $\mathcal N>0$.

\paragraph{Case two: $\alpha\ge\beta$, that is, $p\le q$.}
A direct expansion and rearrangement gives
\begin{equation}
 \mathcal N=D B_1+\alpha\beta(\cosh^2\tau-\cosh^2\eta)\sinh^2(\beta\eta)
 \left[
 \frac{\cosh^2(\beta \eta)}{\cosh^2\eta}
 -\frac{\cosh^2(\alpha \tau)}{\cosh^2\tau}
 \right],
 \label{eq:N-B1}
\end{equation}
where
\begin{equation}
 B_1=D+(\beta -\alpha )(P+Q)-\alpha \beta \cosh^2(\alpha \tau)
 \left(1-\frac{\cosh^2\eta}{\cosh^2\tau}\right).
 \label{eq:B1-definition}
\end{equation}

\begin{lemma}\label{lem:B1-positive}
Let $0<\beta\le\alpha<1$. Keeping $\eta>0$ fixed,
the quantity $B_1$ defined by \eqref{eq:B1-definition} is strictly positive for all $\tau>\eta$.
\end{lemma}
\begin{proof}
At $\tau=\eta$,
$$
 B_1(\eta,\eta)=\sinh((\alpha+\beta)\eta)\cosh((\alpha-\beta)\eta)
 [\tanh((\alpha-\beta)\eta)-(\alpha-\beta)\tanh\eta]\ge0,
$$
where we use the concavity of $\tanh$ and $0\le\alpha-\beta<1$.
Differentiating with respect to the first variable gives
\begin{align*}
 \partial_\tau B_1={}&2\alpha\sinh(\alpha\tau)\cosh(\alpha\tau)\\
 &+(\beta-\alpha)\left[
 \frac{\sinh(\alpha\tau)\cosh(\alpha\tau)}{\cosh^2\tau}
       +\alpha\tanh\tau\cosh(2\alpha\tau)\right]\\
 &-2\alpha^2\beta\sinh(\alpha\tau)\cosh(\alpha\tau)
       \left(1-\frac{\cosh^2\eta}{\cosh^2\tau}\right)
 -\frac{2\alpha\beta\cosh^2(\alpha\tau)\sinh\tau}
        {\cosh^3\tau}\cosh^2\eta .
\end{align*}
The coefficient of $\cosh^2\eta$ is
$$
 \frac{2\alpha\beta\cosh^2(\alpha\tau)}{\cosh^2\tau}
 [\alpha\tanh(\alpha\tau)-\tanh\tau]<0.
$$
Hence replacing $\cosh^2\eta$ by $\cosh^2\tau$ makes the right-hand side strictly smaller.
The resulting expression is
\begin{align*}
 L_0={}&2\alpha\sinh(\alpha\tau)\cosh(\alpha\tau)\\
 &+(\beta-\alpha)
 \left[\frac{\sinh(\alpha\tau)\cosh(\alpha\tau)}{\cosh^2\tau}
                  +\alpha\tanh\tau\cosh(2\alpha\tau)\right]
 -2\alpha\beta\cosh^2(\alpha\tau)\tanh\tau .
\end{align*}
Since $\beta-\alpha\le0$,
$\cosh^{-2}\tau<\cosh^{-2}(\alpha\tau)$ and $\alpha\tanh\tau<\tanh(\alpha\tau)$,
replacing these terms with negative coefficients in turn gives
\begin{align*}
 \partial_\tau B_1>L_0
 &\ge 2\alpha\sinh(\alpha\tau)\cosh(\alpha\tau)
  +(\beta-\alpha)\tanh(\alpha\tau)[1+\cosh(2\alpha\tau)]\\
 &\qquad-2\beta\cosh^2(\alpha\tau)\tanh(\alpha\tau)=0 .
\end{align*}
Therefore $B_1(\tau,\eta)>B_1(\eta,\eta)\ge0$.
\end{proof}

In addition, by \eqref{eq:intersection-sine},
$$
 \frac{\cosh^2(\beta \eta)}{\cosh^2\eta}
 -\frac{\cosh^2(\alpha \tau)}{\cosh^2\tau}
 =\frac{\Lambda}{\cosh^2\tau\cosh^2\eta}>0.
$$
Combining this with $D>0$, $\cosh^2\tau>\cosh^2\eta$ and $\sinh^2(\beta\eta)>0$,
formula \eqref{eq:N-B1} gives $\mathcal N>0$.
The case of equal indices is already covered by the proof above.

\subsection{First-intersection contradiction and disjointness throughout the sector}
By \eqref{eq:ridge-residual}, $G=2\mathcal F/(1+\beta)$ has the same sign as $\mathcal F$.
In the strict Weissler interior, \eqref{eq:initial-separation}
shows that $\mathcal F>0$ near the initial point of the coupling line. If a zero exists,
take the first one; since the function arrives at zero from positive values for the first time,
its left derivative must be non-positive. At any intersection point, however,
\eqref{eq:derivative-factorization}, \eqref{eq:prefactor-positivity}
and Proposition~\ref{lem:N-positive} give
$$
 \mathcal F'=\mathcal K \mathcal N>0,
$$
a contradiction. Hence
$$
 G(\xi ,\theta_C(\xi ))>0,\qquad
 \theta_R(\xi )<\theta_C(\xi )<0
$$
on the whole interval of existence of the coupling line. Since $h_\theta>0$,
we have $h(\tau,\theta_R((1+\alpha)\tau))<0$ along the ridge.
On intervals where the coupling line does not exist, $h(\tau,0)\le0$ and $h_\theta>0$,
so again $h<0$. Thus the two curves are disjoint throughout the fourth-quadrant sector.

\subsection{Continuous extension to the off-axis Weissler boundary}\label{sec:boundary-continuation}
We first show that the coupling line does indeed exist on the boundary. If $\alpha\ne\beta$,
then $\mathcal W=0$ gives
$$
 \sigma=\frac{(\beta-\alpha)C}{\alpha\beta-C^2},\qquad
 \alpha-\sigma C=\frac{\beta(\alpha^2-C^2)}{\alpha\beta-C^2}>0.
$$
Here $\sigma>0$ ensures that the denominator has the same sign as $\beta-\alpha$, while
$$
 (\alpha-C)(\beta+C)=(1-\sigma)(\alpha\beta-C^2)
$$
further ensures that $\alpha^2-C^2$ has the same sign as the denominator. If $\alpha=\beta$,
then $C=\alpha$, and hence $\alpha-\sigma C=\alpha(1-\sigma)>0$.
Thus the coupling branch inside the sector provided by Lemma~\ref{lem:branches}
exists at every off-axis boundary point.

In the strict interior, $\mathcal W>0$ gives positivity near the initial point.
Take strictly interior parameters $\omega_n\to\omega_0$,
where $\omega_0$ is an off-axis Weissler boundary point. Because $h_\theta>0$,
the implicit function theorem and continuity in the parameters show that the coupling line and $G$
converge continuously on every compact subinterval.
The interior conclusion then gives the boundary limit
\begin{equation}
 G_0(\xi ,\theta_{C,0}(\xi ))\ge0.
 \label{eq:boundary-nonnegative}
\end{equation}
If some interior point of the boundary coupling line satisfied $G_0=0$,
the same intersection computation would still give $\mathcal F'=\mathcal K \mathcal N>0$,
so $G_0<0$ would have to hold sufficiently close to its left,
contradicting \eqref{eq:boundary-nonnegative}. At the endpoint $\theta=0$,
the endpoint sign of the ridge gives $G>0$ directly.
Hence the curves remain disjoint for parameters on the Weissler boundary as well.

\subsection{Concluding the norm bound from disjointness}
Since $\mathscr R(z)=\mathscr R(1/z)$, it is enough to look for the maximum on the closed unit disc.
$\mathscr R$ is continuous, so the maximum exists.
If a maximizing point $z_0$ satisfies $0<|z_0|<1$, Lemma~\ref{lem:sector}
places it in the open sector; there $U,V>0$ and $\mathscr R$ is smooth,
so $z_0$ must be a stationary point of the full two-variable ratio.
By the equivalence of the stationary systems, it must lie on both the ridge and the coupling line,
and the two preceding subsections have ruled out such an intersection. Lemma~\ref{lem:sector}
also excludes the origin and shows that the only maximizing point on the unit circle is $z=1$.
Hence the only maximizing direction in the whole complex projective input space is the constant one,
and
$$
 \max_z\mathscr R(z)=\mathscr R(1)=1.
$$
By \eqref{eq:matrix-two-point} this gives $\norm{T_\omega}_{p\to q}\le1$;
constant functions give the reverse lower bound, so the norm is exactly $1$.
The strict monotonicity along the ridge and its derivative computation are given separately in
Appendix~\ref{app:ridge-monotonicity}.

The preceding subsection already covers all off-axis boundary parameters,
so it remains only to add the parameters on the four closed coordinate half-axes.
The origin satisfies the Weissler condition strictly, so $A_{p,q}$ contains a neighbourhood of it.
Together with the convexity in Proposition~\ref{prop:local-structure},
this shows that points off the coordinate axes are dense in $A_{p,q}$;
the operator norm is continuous in $\omega$, so the off-axis conclusion extends to every axis point.
This completes the conclusion for all $1<p,q<2$. Duality completes $2<p,q<\infty$,
and combining this with Section~\ref{sec:prelim} gives Theorem~\ref{mainthm}.

\begin{corollary}[The unique stationary point in the candidate sector]\label{cor:unique-sector}
Let $1<p,q<2$ and let $\omega\in A_{p,q}$ be an off-axis parameter.
Then inside the candidate sector $z=1$ is the only stationary point of the full two-variable ratio
and the only maximizing point.
In the whole complex projective input space the constant direction is also the only maximizing direction.
\end{corollary}
\begin{proof}
Disjointness rules out stationary points of the full two-variable ratio in the open sector,
and hence rules out maximizing points with $0<r<1$. The maximum on the unit circle is unique,
and neither the origin nor infinity is a maximizing point;
the reciprocal symmetry fills in the exterior of the disc.
\end{proof}

\section{Further results and remarks}\label{sec:multipoint}
In this section we show that the sufficiency part of Theorem~\ref{mainthm}
depends on the two-point structure.

\begin{proposition}[A circulant counterexample with positive entries for every $n\ge3$]\label{prop:three-point-counterexample}
For every integer $n\ge3$ there is a real symmetric $n\times n$ circulant matrix with strictly
positive entries whose eigenvalue corresponding to the constant vector has the largest modulus and
for which the Hessian of the norm ratio at the constant vector is negative semidefinite,
while its $(2,4)$ norm is not attained in the constant direction.
One may moreover require the Hessian to be strictly negative definite after removing the constant direction.
\end{proposition}
\begin{proof}
Let $0<\kappa<1$,
and write $\mathsf P_n=\vect1\vect1^\top/n$ and $\mathsf A_\kappa=\mathsf P_n+\kappa(\mathsf I-\mathsf P_n)$.
Its diagonal entries are $[1+(n-1)\kappa]/n$ and its off-diagonal entries are $(1-\kappa)/n$,
so $\mathsf A_\kappa$ has strictly positive entries and is symmetric and circulant.
Its Fourier eigenvalues are $\lambda_0=1$ and $\lambda_m=\kappa$ $(1\le m<n)$,
so the eigenvalue corresponding to the constant vector has the largest modulus.
The ratio given by the constant vector is $\norm{\mathsf A_\kappa\vect1}_4/\norm{\vect1}_2=n^{-1/4}$.

We first verify the local condition.
The ratio is invariant under multiplication by non-zero complex scalars,
so it suffices to consider zero-mean perturbations.
Let $\vect g=\vect g_1+i\vect g_2$ with $\vect g_1,\vect g_2$ real zero-mean vectors,
and write $s_j=\norm{\vect g_j}_2^2$. Since $\mathsf A_\kappa\vect g=\kappa\vect g$,
a direct expansion gives
$$
 \frac{\norm{\mathsf A_\kappa(\vect1+\varepsilon\vect g)}_4^2}{\norm{\vect1+\varepsilon\vect g}_2^2}
 =n^{-1/2}\Big(1-\frac{\varepsilon^2}{n}\big[(1-3\kappa^2)s_1+(1-\kappa^2)s_2\big]\Big)+O(\varepsilon^3).
$$
For $\kappa=1/\sqrt3$ the bracket equals $2s_2/3\ge0$,
so the Hessian in the constant direction is negative semidefinite;
for $0<\kappa<1/\sqrt3$ the bracket is positive definite on the zero-mean subspace,
so the Hessian is strictly negative definite after removing the constant direction.

Next we show that the norm is not attained in the constant direction.
Take $\vect d=(1,1,-2,0,\ldots,0)^\top$ and $\vect f_s=\vect1+s\vect d$. Since $\sum_jd_j=0$,
we have $\mathsf A_\kappa\vect f_s=\vect1+\kappa s\vect d$. From $\sum_jd_j^2=6$,
$\sum_jd_j^3=-6$ and $\sum_jd_j^4=18$ we get
$$
 \norm{\vect f_s}_2^4=(n+6s^2)^2,\qquad
 \norm{\mathsf A_\kappa\vect f_s}_4^4=n+36\kappa^2s^2-24\kappa^3s^3+18\kappa^4s^4,
$$
and hence
$$
 n\norm{\mathsf A_\kappa\vect f_s}_4^4-\norm{\vect f_s}_2^4
 =12n(3\kappa^2-1)s^2-24n\kappa^3s^3+18(n\kappa^4-2)s^4.
$$
Taking $\kappa=4/7$ and $s=-1/4$, the right-hand side equals $597n/9604-9/64$;
it is increasing in $n$, and for $n=3$ it equals $7047/153664>0$. Also $(4/7)^2=16/49<1/3$,
so the Hessian of the norm ratio of $\mathsf A_{4/7}$ at the constant vector is strictly negative
definite after removing the constant direction. Then
$$
 \norm{\mathsf A_{4/7}}_{2\to4}
 \ge\frac{\norm{\mathsf A_{4/7}\vect f_{-1/4}}_4}{\norm{\vect f_{-1/4}}_2}
 >n^{-1/4},
$$
that is, the norm is not attained in the constant direction.
The diagonal entries of the required matrix $\mathsf A_{4/7}$ are $(4n+3)/(7n)$ and its off-diagonal
entries are $3/(7n)$.
\end{proof}

\appendix
\section{Geometric interpretation and figures in polar coordinates}\label{app:geometry}
This appendix uses the input ratio $z=re^{i\theta}$ to display the geometric origin of the method.
The ridge gives the maximizing angle at a fixed radius,
while the coupling line is obtained by eliminating the non-integer-power weights between the angular
and radial stationarity equations.
The original stationary system has the same solutions as the system for the intersections of these two curves.
In the fourth quadrant,
``the coupling line lies above the ridge'' means that at the same radius $\theta_C(r)>\theta_R(r)$,
that is, the coupling line is closer to the real axis.
The change of variable $\xi=-\log r$ only reverses the direction of the parameter and does not
affect the comparison of angles at the same radius.

The curve formed by the minimizing points on the circles $|z|=r$ is called the valley line. From
$$
 U(r,\pi-\theta)-U(r,\theta)=V(r,\pi-\theta)-V(r,\theta)=-4\rho r\cos\gamma\cos\theta,
$$
the minimizing points on a circle can only lie in the left half-plane;
combined with the signs of $\mathscr S_r'$ in the proof of Lemma~\ref{lem:sector},
they lie inside $\pi-\gamma<\theta<\pi+\gamma$.
Replacing $\theta,-\theta$ by $\pi-\psi,\pi+\psi$ and $d_\pm$ by $-2\rho r\cos(\psi\pm\gamma)$ in
the last part of that proof,
the same monotonicity gives $\mathscr S_r(\pi-\psi)<\mathscr S_r(\pi+\psi)$ for $0<\psi<\gamma$.
Moreover, at $\theta=\pi$ we have $U-V=(1-\rho^2)(1-r^2)>0$,
so $\mathscr S_r'(\pi)=q\rho r\sin\gamma\,(V^{(q-2)/2}-U^{(q-2)/2})>0$.
Hence for $0<r<1$ the valley line lies in the second quadrant $\pi-\gamma<\theta<\pi$.
The uniqueness of the minimizing point on each circle,
the smoothness of the valley line and the monotonicity of $\mathscr R$ along it are only illustrated
here and are not proved.

\subsection{Half-angle form of the coupling line and the exit radius}
Cross-multiplying \eqref{eq:polar-coupling} and multiplying by $r$, write
$$
 L_s=(1+\rho^2)(r^p-r^2),\quad
 L_c=2\rho r(1-r^p)\cos\gamma,\quad
 L_d=(1-\rho^2)(r^p+r^2).
$$
The coupling equation becomes
$$
 (L_s\cos\theta-L_c)\sin\gamma+L_d\cos\gamma\sin\theta=0.
$$
With $\upsilon=\tan(\theta/2)$ this gives
\begin{equation}\label{eq:polar-halfangle}
 -(L_s+L_c)\sin\gamma\,\upsilon^2
 +2L_d\cos\gamma\,\upsilon
 +(L_s-L_c)\sin\gamma=0.
\end{equation}
Choose the root in $-\tan(\gamma/2)<\upsilon<0$ and then set $\theta_C=2\arctan\upsilon$;
this is the required elementary branch.
The main text does not substitute this radical into the ridge and differentiate directly;
it passes to hyperbolic functions instead, which preserves the simple multiplicative structure.

If $\alpha>\sigma C$ as in the main text, the coupling line exists for $0<\tau<\tau_*$.
Its exit radius in polar coordinates is
\begin{equation}\label{eq:exit-radius}
 r_*=\exp(-(1+\alpha)\tau_*)\in(0,1).
\end{equation}
Thus the coupling line lies in the fourth-quadrant candidate sector exactly for $r_*<r<1$,
and returns to the real axis at $z=r_*$. In other words, when tracing from $r=1$ towards the centre,
it leaves the sector at $r=r_*$;
for $r<r_*$ there is no need to trace its intersection with the ridge inside that sector.
If $\alpha\le\sigma C$, there is no such branch inside the sector,
and no positive $r_*$ is defined artificially.

\subsection{Local slopes and the Weissler condition}
Near $r=1$ denote the two angles by $\theta_R(r)$ and $\theta_C(r)$. Let
$$
 \mathscr D_\gamma=(2-q)\rho+(1+\rho^2)\cos\gamma
                         +q\rho\cos^2\gamma>0.
$$
Implicit differentiation of the angular equation and of \eqref{eq:polar-halfangle}
gives respectively
\begin{align*}
 \theta_R'(1)&=\frac{(2-q)(1-\rho^2)\sin\gamma}{2\mathscr D_\gamma},\\
 \theta_C'(1)&=\frac{\sin\gamma[(1+\rho^2)(2-p)-2p\rho\cos\gamma]}
                         {2(1-\rho^2)\cos\gamma}.
\end{align*}
After expressing the difference over a common denominator and collecting its numerator in powers of $\cos\gamma$,
we obtain the factorization
\begin{equation}\label{eq:polar-slope-gap}
 \theta_R'(1)-\theta_C'(1)
 =\frac{pq(1+\rho^2)\sin\gamma
       [\,\rho\cos\gamma+(1+\rho^2)/2\,]}
       {2(1-\rho^2)\cos\gamma\,\mathscr D_\gamma}\,\mathcal W.
\end{equation}
The prefactor is strictly positive.
\begin{remark}[The Weissler condition and the initial slopes of the two stationary curves]
\label{rem:weissler-slope}
The ridge equation and the coupling equation are both zero sets obtained from the first-order
stationarity conditions of the same objective function $\mathscr R$, but by different eliminations.
Both curves pass through $z=1$;
hence differentiating the two first-order equations implicitly at that point amounts to comparing
how the corresponding first-order stationarity conditions change along the other direction.
This change is governed by the second variation at $z=1$ of $\mathscr L_\omega=\log\mathscr R_\omega$.
Concretely, differentiating $G(-\log r,\theta_R(r))=0$ gives
$$
 c_1=G_\theta(0,0)
 \bigl[\theta_R'(1)-\theta_C'(1)\bigr].
$$
Moreover, \eqref{eq:endpoint-hessians}
shows that this second variation is governed by the Cayley quantity $\mathcal W$,
as displayed in \eqref{eq:polar-slope-gap}.
Thus the strict Weissler condition gives the initial separation of the two curves.
On the boundary the difference of slopes vanishes,
and the strict sign of the third-order term is then given by Appendix~\ref{app:cubic}.
\end{remark}

\subsection{Classification of the admissible extrema in two real variables}
Let $\mathscr L_\omega(z)=\log\mathscr R_\omega(z)$.
For off-axis $\omega\in A_{p,q}$ we have $0<|\omega|<1$, and
\begin{equation}\label{eq:endpoint-hessians}
 \nabla^2\mathscr L_\omega(1)=-\frac14\mathsf W_{p,q}(\omega),
 \qquad
 \nabla^2\mathscr L_\omega(-1)=-\frac14\mathsf W_{p,q}(1/\omega).
\end{equation}
The second formula comes from $\mathscr R_\omega(-z)=|\omega|\mathscr R_{1/\omega}(z)$.

\begin{proposition}\label{prop:endpoint-types}
Let $1<p,q<2$ and let $\omega\in A_{p,q}$ be an off-axis parameter.
Then $z=-1$ cannot be a local maximum. If $p\le q$, it is a strict local minimum. If $p>q$,
a non-degenerate Hessian admits only the two possibilities of being positive definite or indefinite,
corresponding respectively to a strict minimum and to a saddle point;
the boundary between the two types allows a positive semidefinite Hessian.
\end{proposition}
\begin{proof}
A local maximum would require $1/\omega\in A_{p,q}\subseteq\D$, contradicting $|\omega|<1$.
If $p<q$, write for arbitrary $v$
\begin{align*}
 Q_q(v/\omega)-Q_p(v)
 ={}&[Q_q-Q_p](v/\omega)\\
    &+[Q_p(v/\omega)-Q_q(v)]+[Q_q-Q_p](v).
\end{align*}
The three terms are non-negative; if their sum vanishes,
the first and third terms force $\Re(v/\omega)=\Re v=0$, and an off-axis $\omega$ then forces $v=0$.
Hence $\mathsf W_{p,q}(1/\omega)$ is negative definite. For $p=q$,
the original Weissler condition is just the condition with the indices interchanged.
The inverse-matrix argument below provides a unique global minimum,
and hence also a strict local minimum; when the original parameters lie on the boundary,
its Hessian may degenerate.
For non-diagonal indices with $p>q$ the Hessian cannot be negative definite or negative semidefinite,
and the remaining non-degenerate types are the two stated ones.
\end{proof}
At an off-axis boundary point with $p=q$,
``strict local minimum'' does not require a positive definite Hessian;
this is compatible with higher-order tangency.

\begin{figure}[p]\centering
\includegraphics[height=.52\textheight]{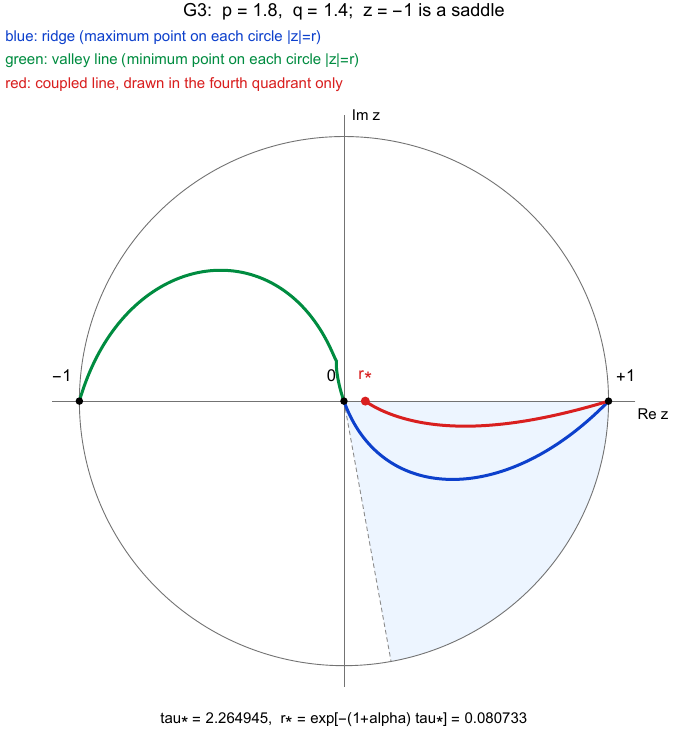}
\par\medskip
\includegraphics[width=.92\textwidth]{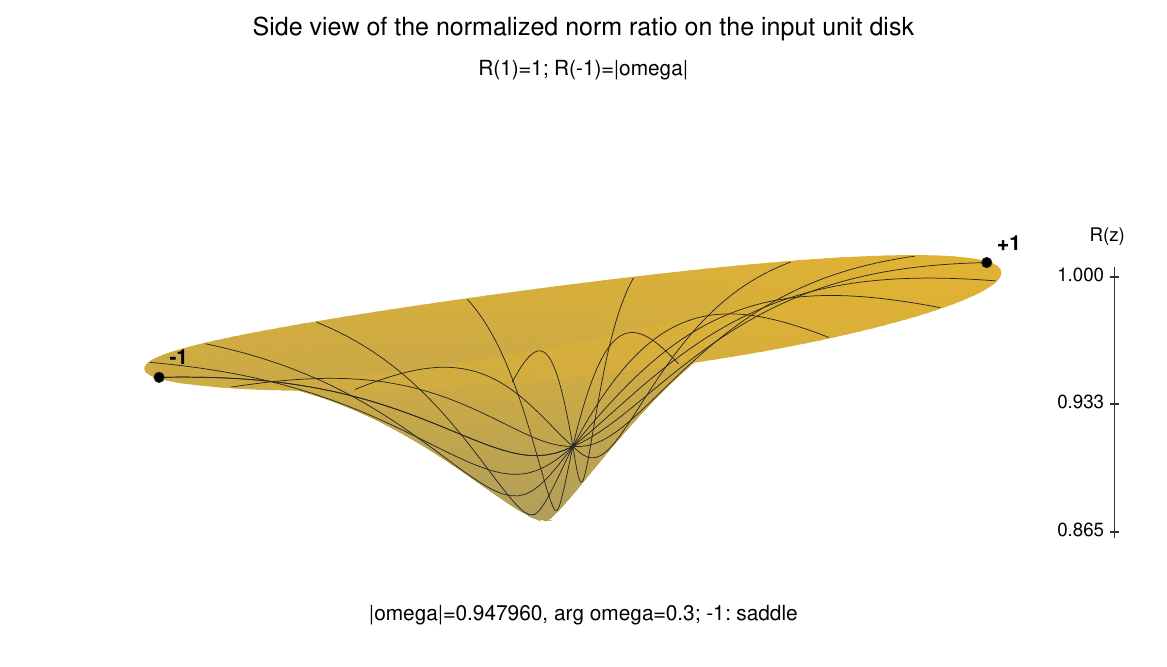}
\caption{G3: the ridge (blue) and the valley line (green) inside the unit disc, together with the coupling line (red) in the fourth quadrant; the lower panel is a side view of the norm ratio. The upper panel marks the exit radius of the coupling line: where it exists, $\theta_C(r)>\theta_R(r)$ for $r_*<r<1$.}\label{fig:G3}
\end{figure}

\begin{proposition}[Stationary points on the unit circle and an interior minimum]\label{prop:circle-interior-stationary}
Let $1<p,q<2$, and let $\omega\in A_{p,q}$ lie off the coordinate axes,
with $\Re\omega>0$ and $\Im\omega>0$ as in the main text.
The stationary points of $\mathscr R_\omega$, viewed as a function of two real variables,
that lie on the unit circle $|z|=1$ are exactly $z=\pm1$. If $z=-1$ is not a local minimum,
then there is a point $z_*$ with $0<|z_*|<1$ at which $\mathscr R_\omega$ attains its global minimum,
and $\mathscr R_\omega(z_*)<\mathscr R_\omega(-1)=|\omega|$. In particular,
the open unit disc contains at least one stationary point distinct from $z=\pm1$.
\end{proposition}
\begin{proof}
Using $A,B,\Phi$ from the main text, at $\xi=0$ we have $A_\xi=1-\rho^2$ and $B_\xi=-(1-\rho^2)$, so
$$
\Phi_\xi(0,\theta)
=\frac{(1-\rho^2)
 [A(0,\theta)^{(q-2)/2}-B(0,\theta)^{(q-2)/2}]}
 {2[A(0,\theta)^{q/2}+B(0,\theta)^{q/2}]}.
$$
Since $A,B>0$, $q<2$ and $0<\rho<1$, this vanishes if and only if $A(0,\theta)=B(0,\theta)$.
Moreover,
$$
A(0,\theta)-B(0,\theta)=4\rho\sin\gamma\sin\theta.
$$
Thus a stationary point of the full function must have $\theta=0$ or $\pi$ modulo $2\pi$.
Both $z=\pm1$ are Fourier stationary points,
so these are exactly the stationary points on the unit circle.

The ratio $\mathscr R_\omega$ extends continuously to the compact complex projective input space
$\C\cup\{\infty\}$ and therefore attains a global minimum. Since $p,q>1$ and $\omega\ne0$,
the ratio is $C^1$ in every local coordinate chart, even where an output component vanishes;
hence every global minimizer is a stationary point.
The identity $\mathscr R_\omega(1)=1>|\omega|=\mathscr R_\omega(-1)$ excludes $1$,
and the hypothesis excludes $-1$.
The directional-derivative computation at the origin in the proof of Lemma~\ref{lem:sector}
excludes $0$, and reciprocal symmetry excludes $\infty$.
The first part also excludes any minimizer on the unit circle.
If a chosen minimizer lies outside the disc,
its reciprocal is still a global minimizer and lies inside. We may therefore choose $0<|z_*|<1$.
Finally, since $-1$ is not a local minimum,
every neighbourhood of it contains a point with a smaller value,
so the global minimum is strictly smaller than $\mathscr R_\omega(-1)$.
\end{proof}
In Figure~\ref{fig:G3}, $H(-1)$ is indefinite, so this case has an interior minimizer as above.
This is consistent with the main text,
which excludes additional stationary points only in the candidate sector for the maximum.

\subsection{The global minimum given by the inverse matrix}
\begin{proposition}\label{prop:inverse-minimum}
Let $1<p,q<2$, let $\omega\in A_{p,q}$ be off-axis,
and suppose $\nabla^2\mathscr L_\omega(-1)\succeq0$. Then $\omega\in A_{q,p}$ and
$$
 \min_{z\in\C\cup\{\infty\}}\mathscr R_\omega(z)=|\omega|,
$$
the minimizing direction being unique and corresponding to $z=-1$.
\end{proposition}
\begin{proof}
The Hessian condition is equivalent to $Q_q(v/\omega)\ge Q_p(v)$.
Putting $v=\omega u$ gives $Q_p(\omega u)\le Q_q(u)$, that is, $\omega\in A_{q,p}$.
By the main theorem, $\|T_\omega\|_{q\to p}=1$.
Let $\mathsf J f(\varepsilon)=\varepsilon f(\varepsilon)$;
then $\mathsf J$ is an isometry on every two-point $L^s$ space, and
$$
 T_\omega^{-1}=T_{1/\omega}
                 =\omega^{-1}\mathsf J T_\omega\mathsf J.
$$
Hence $\|T_\omega^{-1}\|_{q\to p}=|\omega|^{-1}$, so that $\|T_\omega f\|_q\ge|\omega|\|f\|_p$.
Taking $a=0$ and $b\ne0$ gives equality. Uniqueness follows from Corollary~\ref{cor:unique-sector}
with the indices interchanged to $(q,p)$.
\end{proof}

The inverse matrix also provides a strictly increasing geometric path,
but it is not the valley line at fixed input radius.
Along the ridge of the $(q,p,\omega)$ problem with the indices interchanged,
take $g(r)=(1,r e^{i\theta_R^\sharp(r)})^\top$, $0\le r\le1$,
where the superscript $\sharp$ only marks the ridge after interchanging the indices. Then set
$$
 \vect f(r)=T_\omega^{-1}\mathsf Jg(r)
          =\omega^{-1}\mathsf J T_\omega g(r).
$$
The ratio of this input satisfies
$$
 \frac{\|T_\omega\vect f(r)\|_q}{\|\vect f(r)\|_p}
 =\frac{|\omega|\|g(r)\|_q}{\|T_\omega g(r)\|_p}.
$$
The right-hand side decreases strictly in $r$,
so tracing backwards gives a strictly increasing path starting from $z=-1$.
The other end of this path is in general not $z=0$:
for $g(0)=(1,0)^\top$ the original input ratio is $-c$.
A general linear fractional transformation does not preserve circles centred at the origin.
Hence the statement that ``the original polar valley line increases strictly from $-1$ to $0$ and then,
joined to the ridge, all the way to $1$'' is stronger than the inverse-matrix norm conclusion,
and we do not present it here as a proved result.

\subsection{Strict monotonicity along the ridge}\label{app:ridge-monotonicity}
\begin{proposition}\label{prop:ridge-monotonicity}
Let $1<p,q<2$ and let $\omega\in A_{p,q}$ be an off-axis parameter,
normalized as in the main text by symmetry so that $\Re\omega>0$ and $\Im\omega>0$.
Then $\mathscr R$ increases strictly along the ridge as the radius $r\in(0,1)$ increases.
Equivalently, for $\phi(\xi)=\Phi(\xi,\theta_R(\xi))$ we have $\phi'(\xi)<0$ for $\xi>0$.
\end{proposition}
\begin{proof}
By Lemma~\ref{lem:sector}, the maximum on each circle with fixed $\xi\ge0$ is attained on the ridge.
Write $\phi(\xi)=\Phi(\xi,\theta_R(\xi))$. On the ridge, \eqref{eq:angular-stationarity}
gives $A^{(q-2)/2}:B^{(q-2)/2} =\sin(\gamma+\theta):\sin(\gamma-\theta)$, hence
$$
 \phi'(\xi)=\frac12\left[
       \frac{\mathcal N_r}{\mathcal D_r}-\tanh\frac{p\xi}{2}\right],
$$
where
\begin{align*}
 \mathcal N_r
 &=\sin(\gamma+\theta)A_\xi+\sin(\gamma-\theta)B_\xi\\
 &=2(1+\rho^2)S\cos\theta\sinh\xi
   +2(1-\rho^2)C\sin\theta\cosh\xi,\\
 \mathcal D_r
 &=\sin(\gamma+\theta)A+\sin(\gamma-\theta)B\\
 &=2(1+\rho^2)S\cos\theta\cosh\xi
   +2(1-\rho^2)C\sin\theta\sinh\xi+4\rho SC>0.
\end{align*}
Subtracting term by term with the hyperbolic subtraction formula,
$$
 \mathcal N_r\cosh\tau-\mathcal D_r\sinh\tau
       =2(1+\rho^2)h(\tau,\theta).
$$
Therefore
$$
 \phi'(\xi)
 =\frac{(1+\rho^2)h(\tau,\theta_R(\xi))}
        {\mathcal D_r\cosh\tau}<0,\qquad \xi>0.
$$
The strict sign comes from the disjointness proved throughout and from $h_\theta>0$.

Here $h<0$ also covers the intervals of radius on which the coupling line does not exist;
see the disjointness argument in the main text. Since $\xi=-\log r$,
this gives the strict increase in $r$.
\end{proof}

\subsection{Figures for the three non-degenerate classes}
One parameter set is chosen for each of the three cases: the strict minimum for $p<q$,
the strict minimum for $p>q$, and the saddle point for $p>q$. No example across $2$ is added,
and the same class is not repeated. Write $H(\pm1)=\nabla^2\mathscr L_\omega(\pm1)$.
In the figures $H(1)$ is negative semidefinite while $H(-1)$ is positive semidefinite or indefinite;
the stationary-point types at $z=\pm1$ are all checked against \eqref{eq:endpoint-hessians}.
The degenerate boundary is the boundary between the above types and does not count as an additional non-degenerate type.
\begin{center}\small
\begin{tabular}{c c c c}\toprule
No. & $(p,q)$ & $(|\omega|,\arg\omega)$ & Hessian spectrum at $-1$\\\midrule
G1 & $(1.4,1.8)$ & $(0.650655,0.6)$ & $(0.27965, 0.43330)$\\
G2 & $(1.5,1.4)$ & $(0.800000,0.3)$ & $(0.01144, 0.16043)$\\
G3 & $(1.8,1.4)$ & $(0.947960,0.3)$ & $(-0.09465, 0.03413)$\\
\bottomrule\end{tabular}
\end{center}

For each class one plan view of the unit disc and one side view of the three-dimensional graph of
the function are given.
In the plan view the ridge and the valley line are drawn in the whole unit disc,
while the coupling line is drawn only in the fourth quadrant. When the coupling line exists,
its exit position is marked on the real axis by $r_*$,
and $\tau_*$ together with the relation \eqref{eq:exit-radius} are listed as well.
If for some class the coupling line does not enter the sector, this is indicated in the figure,
and no non-existent curve or $r_*$ is invented.
In G1 and G2 the Hessian $H(-1)$ is positive definite,
and numerical computation shows that $\mathscr R$ increases strictly along the valley line from $z=-1$ to $z=0$;
this monotonicity observation is not asserted for G3, where $z=-1$ is a saddle point.
This phenomenon is only illustrated and is not proved in this paper;
the paper also does not discuss whether,
in the left-hand sector $\{re^{i\theta}:|\theta-\pi|<\gamma\}$ (the candidate region for the minimum),
the branch of the coupling line through $z=-1$ intersects the valley line.
The three-dimensional figures display the normalized ratio over the whole unit disc,
with $z=\pm1$ marked.
The figures help to explain the geometry and play no role in the rigorous proof.
\begin{figure}[p]\centering
\includegraphics[height=.52\textheight]{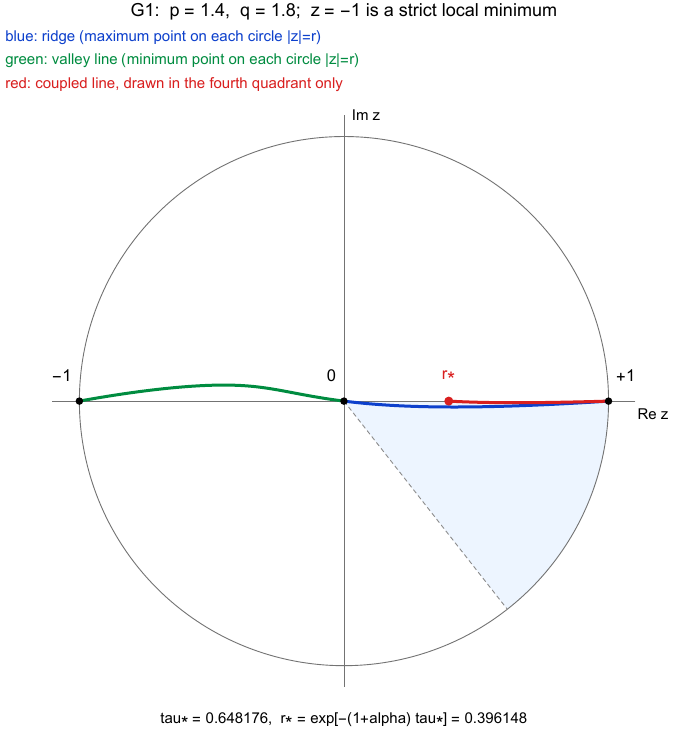}
\par\medskip
\includegraphics[width=.92\textwidth]{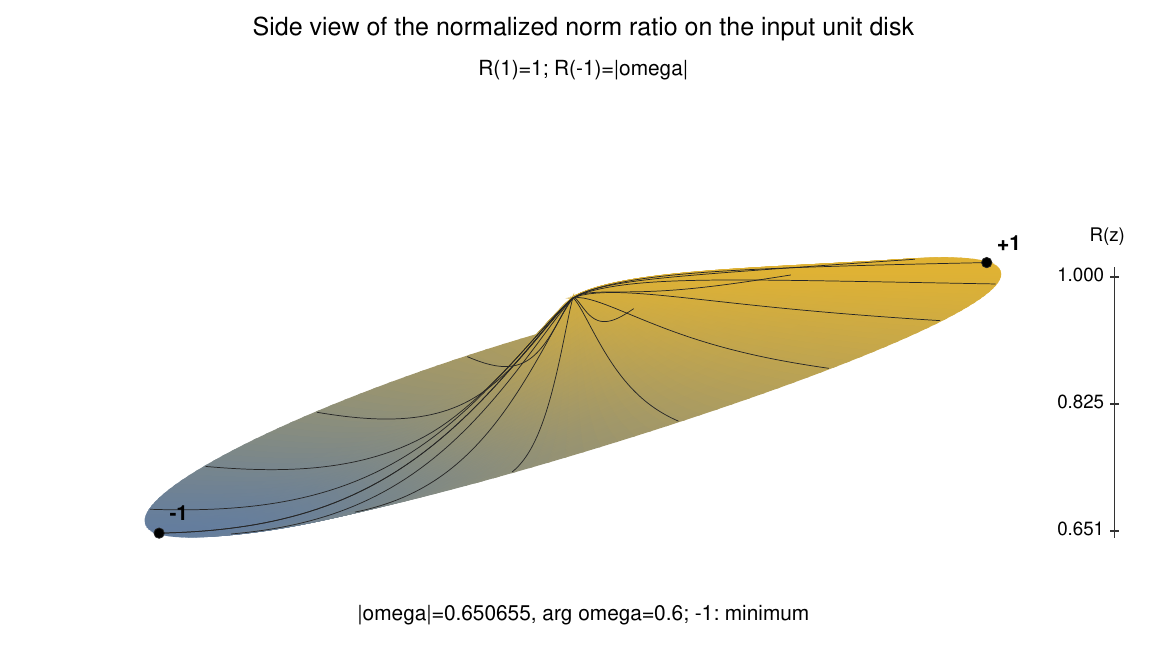}
\caption{G1: the ridge (blue) and the valley line (green) inside the unit disc, together with the coupling line (red) in the fourth quadrant; the lower panel is a side view of the norm ratio. The upper panel marks the exit radius of the coupling line: where it exists, $\theta_C(r)>\theta_R(r)$ for $r_*<r<1$.}\label{fig:G1}
\end{figure}
\clearpage
\begin{figure}[p]\centering
\includegraphics[height=.52\textheight]{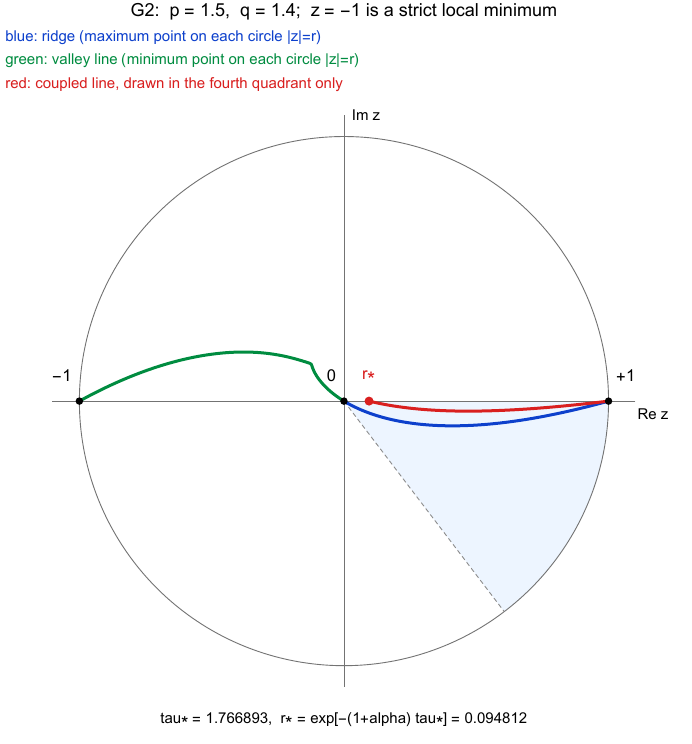}
\par\medskip
\includegraphics[width=.92\textwidth]{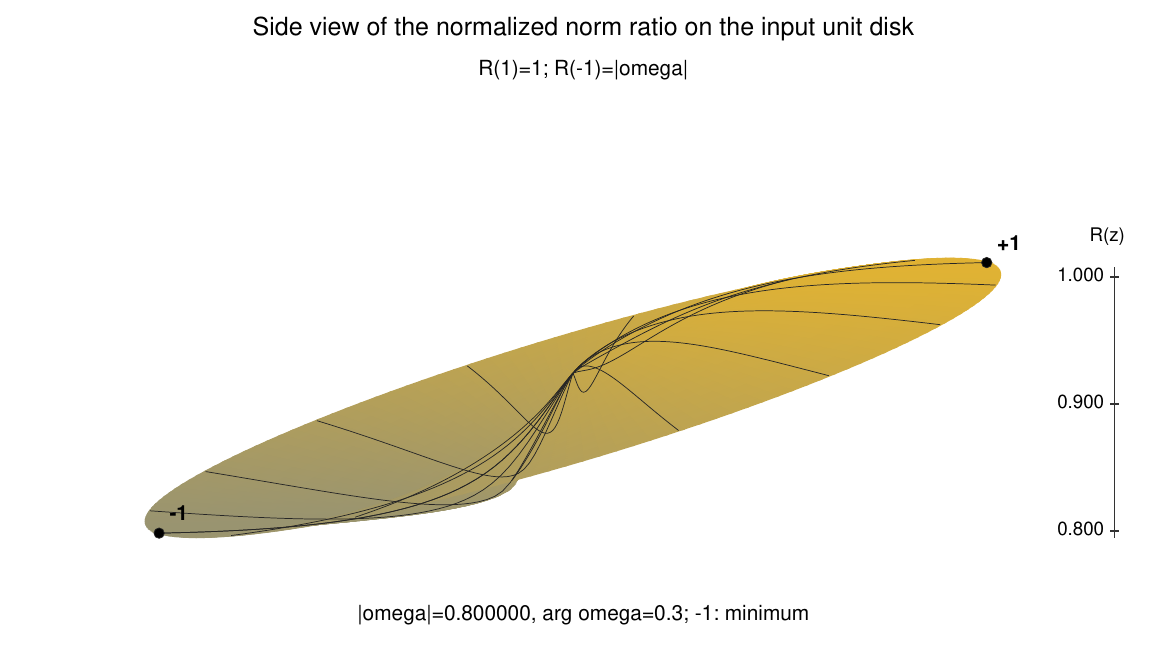}
\caption{G2: the ridge (blue) and the valley line (green) inside the unit disc, together with the coupling line (red) in the fourth quadrant; the lower panel is a side view of the norm ratio. The upper panel marks the exit radius of the coupling line: where it exists, $\theta_C(r)>\theta_R(r)$ for $r_*<r<1$.}\label{fig:G2}
\end{figure}
\clearpage
\clearpage

\section{\texorpdfstring{The third-order coefficient on the\\ Weissler boundary}{The third-order coefficient on the Weissler boundary}}\label{app:cubic}
Here we prove directly the strict initial separation on the off-axis boundary,
without relying on the limit of a family of interior curves.
We keep $\alpha,\beta,\sigma,\delta,C,S,\xi$ from the main text and assume $\mathcal W=0$.
Here $0<\alpha,\beta,\sigma,\delta,C,S<1$, and $\xi$ is a real variable near the initial point.
Section~\ref{sec:boundary-continuation} has already shown that $\alpha>\sigma C$,
so the coupling line exists near the initial point. Let
$$
\theta_C(\xi)=k_1\xi+k_3\xi^3+O(\xi^5).
$$
By $h(-\tau,-\theta)=-h(\tau,\theta)$ and the uniqueness of the implicit function,
this branch is odd.
Put $\lambda_p=1/(1+\alpha)\in(1/2,1)$ and $\kappa_p=\alpha/(1+\alpha)\in(0,1/2)$.
Comparing the first-order and third-order terms of the coupling equation gives the real coefficients
\begin{align*}
 k_1&=-\frac{S(\alpha-\sigma C)}{(1+\alpha)\delta C}<0,\\
 k_3&=\frac{k_1^3}{6}-\frac{k_1\kappa_p^2}{2}
 -\frac{S\kappa_p^3}{6\delta C}
 +\frac{S\kappa_p k_1^2}{2\delta C}
 +\frac{\sigma S\lambda_p^3}{6\delta}.
\end{align*}
Write the Taylor coefficients
$$
 \mathscr U_0=1+\sigma C>1,\quad
 \mathscr U_2=\frac{1-\sigma Ck_1^2}{2},\quad
 \mathscr V_1=\delta+\sigma Sk_1,\quad
 \mathscr V_3=\frac\delta6+\sigma S(k_3-k_1^3/6).
$$
Then
$$
 \frac{\mathscr V}{\mathscr U}
 =\frac{\mathscr V_1}{\mathscr U_0}\xi
 +\left(\frac{\mathscr V_3}{\mathscr U_0}
        -\frac{\mathscr V_1\mathscr U_2}{\mathscr U_0^2}\right)\xi^3
 +O(\xi^5).
$$
Substituting $\tan s=s+s^3/3+O(s^5)$ and $\arctanh s=s+s^3/3+O(s^5)$ into $G$ gives
\begin{equation}\label{eq:cubic-recursion}
\begin{aligned}
 c_3=2\bigg[&\frac{\beta}{1+\beta}
 \left(\frac{\mathscr V_3}{\mathscr U_0}
       -\frac{\mathscr V_1\mathscr U_2}{\mathscr U_0^2}
       +\frac{\mathscr V_1^3}{3\mathscr U_0^3}\right)\\
 &+\frac CS\left(k_3+\frac{k_1^3}{3}\right)
 +\frac{C^3k_1^3}{3S^3}\bigg].
\end{aligned}
\end{equation}
On the boundary the first-order term vanishes, so $G(\xi,\theta_C(\xi))=c_3\xi^3+O(\xi^5)$.
In the following seven steps we compute $c_3$ and prove $c_3>0$.

\subsection{Boundary substitution}
Define
$$
 d=\alpha-\sigma C\in(0,\alpha),\qquad
 \mathcal L=C(1+\alpha)-\sigma(\alpha+C^2)>0.
$$
The positivity $d>0$ was proved in the main text.
From the boundary relation $\beta(C-\sigma\alpha)=Cd>0$ we get $C-\sigma\alpha>0$,
and $\mathcal L=(C-\sigma\alpha)+Cd=(1+\beta)(C-\sigma\alpha)>0$. Hence
\begin{equation}\label{eq:cubic-boundary-substitution}
 \frac{\beta}{1+\beta}=\frac{Cd}{\mathcal L},\qquad
 \mathscr V_1=\frac{\mathcal L\mathscr U_0}{(1+\alpha)\delta C}>0.
\end{equation}
The second formula comes from the identity, obtained by direct expansion,
\begin{equation}\label{eq:cubic-key-identity}
 \mathcal L\mathscr U_0+\sigma S^2d=(1+\alpha)C\delta^2.
\end{equation}
Substituting $k_1=-Sd/[(1+\alpha)\delta C]$ into $k_3$ and putting the terms over a common denominator gives
$$
 k_3=\frac{S\{S^2d^2(2\alpha+\sigma C)
        +\delta^2C^2[2\alpha^3+\sigma C(1-3\alpha^2)]\}}
 {6(1+\alpha)^3\delta^3C^3}.
$$
Here the two groups combine respectively the terms of the recursion containing $S^3$ and those containing $S\delta^2$.

\subsection{Six blocks and a common denominator}
In \eqref{eq:cubic-recursion} we first combine the two terms containing $k_3$.
By \eqref{eq:cubic-key-identity}, their coefficient becomes
$$
 2\left(\frac{Cd}{\mathcal L}\frac{\sigma S}{\mathscr U_0}+\frac CS\right)
 =\frac{2(1+\alpha)C^2\delta^2}{S\mathcal L\mathscr U_0}.
$$
Take the positive common denominator
$$
 M=3(1+\alpha)^3C^2\delta^3\mathcal L\mathscr U_0>0.
$$
The table below splits $c_3$ into six blocks;
each block already includes the factor $2$ outside the square brackets in \eqref{eq:cubic-recursion}.
\begingroup
\renewcommand{\arraystretch}{1.65}
\begin{longtable}{@{}p{.29\textwidth}p{.45\textwidth}p{.17\textwidth}@{}}
\toprule
Source & Contribution to $c_3$ & Scaled by $M$\\
\midrule
\endhead
the $\sigma Sk_3$ term in $\mathscr V_3$, together with $(C/S)k_3$
& $\displaystyle\frac{2(1+\alpha)C^2\delta^2k_3}{S\mathcal L\mathscr U_0}$
& $h_{1a}+h_{1b}$\\
$\delta/6$ in $\mathscr V_3$
& $\displaystyle\frac{Cd\delta}{3\mathcal L\mathscr U_0}$ & $h_2$\\
$-\mathscr V_1\mathscr U_2/\mathscr U_0^2$
& $\displaystyle-\frac{d(1-\sigma Ck_1^2)}{(1+\alpha)\delta\mathscr U_0}$
& $h_{3a}+h_{3b}$\\
$-\sigma Sk_1^3/6$ in $\mathscr V_3$
& $\displaystyle\frac{\sigma S^4d^4}{3(1+\alpha)^3\delta^3C^2\mathcal L\mathscr U_0}$ & $h_4$\\
$\mathscr V_1^3/(3\mathscr U_0^3)$
& $\displaystyle\frac{2d\mathcal L^2}{3(1+\alpha)^3\delta^3C^2}$ & $h_5$\\
$(C/S)k_1^3/3+C^3k_1^3/(3S^3)$
& $\displaystyle-\frac{2d^3}{3(1+\alpha)^3\delta^3C^2}$ & $h_6$\\
\bottomrule
\end{longtable}
\endgroup
The numerator blocks in the table are defined by
\begin{align*}
 h_{1a}&=(1+\alpha)C\delta^2S^2d^2(2\alpha+\sigma C),\\
 h_{1b}&=(1+\alpha)C^3\delta^4[2\alpha^3+\sigma C(1-3\alpha^2)],\\
 h_2&=(1+\alpha)^3C^3\delta^4d,\\
 h_{3a}&=-3(1+\alpha)^2C^2\delta^2\mathcal Ld,\qquad
 h_{3b}=3\sigma S^2C\mathcal Ld^3,\\
 h_4&=\sigma S^4d^4,\qquad
 h_5=2d\mathcal L^3\mathscr U_0,\qquad
 h_6=-2d^3\mathcal L\mathscr U_0.
\end{align*}
These blocks are all real; they are not required individually to be positive.
Let $R$ be the sum of the eight terms; then $c_3=R/M$.

\subsection{Combining eight terms into five}
To exhibit the common factor before expanding, define five real blocks
\begin{align*}
 R_1&=\alpha(1+\alpha)\delta^4C^3
 [1+2\alpha+3\alpha^2-2(1+2\alpha)\sigma C],\\
 R_2&=3\alpha(1+\alpha)\delta^2CS^2d^2,\\
 R_3&=h_{3a},\qquad R_4=h_{3b},\\
 R_5&=\mathcal L\mathscr U_0d[2\mathcal L^2-(3-C^2)d^2].
\end{align*}
First replace $\sigma S^2d$ using \eqref{eq:cubic-key-identity}, which gives
\begin{align*}
 h_4+h_5+h_6
 &=S^2d^3[(1+\alpha)C\delta^2-\mathcal L\mathscr U_0]
  +2d\mathcal L^3\mathscr U_0-2d^3\mathcal L\mathscr U_0\\
 &=(1+\alpha)C\delta^2S^2d^3+R_5.
\end{align*}
Here we used $S^2+2=3-C^2$. Then, since $2\alpha+\sigma C+d=3\alpha$,
$$
 h_{1a}+(1+\alpha)C\delta^2S^2d^3=R_2.
$$
Finally, substituting $d=\alpha-\sigma C$ into $h_{1b}+h_2$ gives
\begin{align*}
 h_{1b}+h_2
 &=(1+\alpha)C^3\delta^4
 [2\alpha^3+\sigma C(1-3\alpha^2)+(1+\alpha)^2d]\\
 &=R_1.
\end{align*}
Hence $R=R_1+R_2+R_3+R_4+R_5$.

\subsection{Three quotients and the polynomial \texorpdfstring{$\mathscr P$}{P}}\label{sec:cubic-polynomial}
First eliminate $S^2$ and $\delta^2$ using $S^2=1-C^2$ and $\delta^2=1-\sigma^2$,
and regard $R_1+R_2$ and $R_3+R_4$ as polynomials in $\sigma$.
Under the formal substitution $\sigma=-1/C$ we have $\delta^2C^2=-S^2$ and $d=1+\alpha$;
both polynomials then vanish, so both contain the factor $\mathscr U_0=1+\sigma C$.
This is only an algebraic substitution used to prove divisibility of the polynomials,
and it does not allow the admissible parameters to take the value $\sigma=-1/C$.
The factor is already explicit in $R_5$.

For example, using \eqref{eq:cubic-key-identity} and $(1+\alpha)-d=\mathscr U_0$, we get
\begin{align*}
 R_3+R_4
 &=-3C\mathcal Ld[(1+\alpha)^2C\delta^2-\sigma S^2d^2]\\
 &=-3C\mathcal Ld\mathscr U_0[(1+\alpha)\mathcal L+\sigma S^2d].
\end{align*}
The three quotients are
\begin{align*}
 \frac{R_1+R_2}{\mathscr U_0}
 &=\alpha(1+\alpha)C\delta^2
  \big[3\alpha^2+(1+2\alpha)C^2\\
 &\qquad-3C(\alpha^2+2\alpha+C^2)\sigma
        +2(1+2\alpha)C^2\sigma^2\big],\\
 \frac{R_3+R_4}{\mathscr U_0}
 &=-3C\mathcal Ld[(1+\alpha)\mathcal L+\sigma S^2d],\\
 \frac{R_5}{\mathscr U_0}
 &=\mathcal Ld[2\mathcal L^2-(3-C^2)d^2].
\end{align*}
Substituting $d,\mathcal L,S^2,\delta^2$ into the three quotients and collecting in ascending powers of $\sigma$,
the constant terms cancel and the sum of the quotients is $\sigma\mathscr P$, where
$$
 \mathscr P=\mathscr P_0+\sigma\mathscr P_1
             +\sigma^2\mathscr P_2+\sigma^3\mathscr P_3.
$$
Taking $\mathscr P_0$ as an example, the coefficients of $\sigma$ in the three quotients give,
respectively,
\begin{align*}
 \mathscr P_0={}&-3\alpha(1+\alpha)C^2(\alpha^2+2\alpha+C^2)\\
 &+3(1+\alpha)C^2[\alpha^2(1+2\alpha)+(1+2\alpha)^2C^2]\\
 &+3\alpha^4+(3\alpha^2-7\alpha^4)C^2
  -(2+12\alpha+21\alpha^2+12\alpha^3)C^4\\
 ={}&3\alpha^4-4\alpha^4C^2+C^4.
\end{align*}
Collecting the other three in powers of $C$ in the same way gives
\begin{align*}
 \mathscr P_1&=-6\alpha^3C+(-2\alpha+8\alpha^3)C^3,\\
 \mathscr P_2&=-2\alpha^4+(6\alpha^2+3\alpha^4)C^2-6\alpha^2C^4-C^6,\\
 \mathscr P_3&=2\alpha^3C+(-2\alpha-4\alpha^3)C^3+4\alpha C^5.
\end{align*}
Here cancellation makes the coefficient of $C^5$ in $\mathscr P_1$ and the coefficient of $C^7$ in
$\mathscr P_3$ both vanish.
Cancelling the factor $\mathscr U_0>0$ in $R=\sigma\mathscr U_0\mathscr P$ gives
\begin{equation}\label{eq:cubic-P}
 c_3=\frac{\sigma\mathscr P(\alpha,\sigma,C)}
 {3(1+\alpha)^3C^2\delta^3\mathcal L}.
\end{equation}
The denominator is strictly positive, so it remains only to prove $\mathscr P>0$.

\subsection{From \texorpdfstring{$\mathscr P$}{P} to the cubic polynomial \texorpdfstring{$\mathscr T$}{T}}
Assume first that $\alpha\ne\beta$. The boundary relations give
$$
 \sigma=\frac{(\beta-\alpha)C}{\alpha\beta-C^2},\qquad
 \delta^2=\frac{(\alpha^2-C^2)(\beta^2-C^2)}{(\alpha\beta-C^2)^2},\qquad
 \mathcal L=\frac{(1+\beta)C(\alpha^2-C^2)}{\alpha\beta-C^2}>0.
$$
Here $\alpha\beta-C^2\ne0$. Since $0<\sigma<1$,
the actual parameters fall into exactly one of the two branches
$$
 0<C<\alpha<\beta<1\quad(p>q),\qquad
 0<\beta<\alpha<C<1\quad(p<q).
$$
Indeed, $\sigma>0$ determines that $\alpha\beta-C^2$ has the same sign as $\beta-\alpha$, and then
$$
 (\alpha-C)(\beta+C)=(1-\sigma)(\alpha\beta-C^2)
$$
gives the stated ranges.

Put $e=\beta-\alpha\in(-1,0)\cup(0,1)$; then $\alpha\beta-C^2=(\alpha^2-C^2)+\alpha e$.
Substituting $\sigma=eC/(\alpha\beta-C^2)$, clearing denominators and collecting in $e$ gives
\begin{align*}
 (\alpha\beta-C^2)^3\mathscr P
 ={}&(\alpha^2-C^2)^3\mathscr P_0\\
 &+e(\alpha^2-C^2)^2(3\alpha\mathscr P_0+C\mathscr P_1)\\
 &+e^2(\alpha^2-C^2)
  (3\alpha^2\mathscr P_0+2\alpha C\mathscr P_1+C^2\mathscr P_2)\\
 &+e^3(\alpha^3\mathscr P_0+\alpha^2C\mathscr P_1
       +\alpha C^2\mathscr P_2+C^3\mathscr P_3).
\end{align*}
The factors of the last two brackets are given explicitly by the following two formulas:
\begin{align*}
 3\alpha^2\mathscr P_0+2\alpha C\mathscr P_1+C^2\mathscr P_2
 &=(\alpha^2-C^2)
 [9\alpha^4+(-5\alpha^2-12\alpha^4)C^2+7\alpha^2C^4+C^6],\\
 \alpha^3\mathscr P_0+\alpha^2C\mathscr P_1+\alpha C^2\mathscr P_2+C^3\mathscr P_3
 &=(\alpha^2-C^2)^2
 [3\alpha^3+(-2\alpha-4\alpha^3)C^2+3\alpha C^4].
\end{align*}
Hence the whole expression contains the factor $(\alpha^2-C^2)^2$.
These two factorizations can also be found from the Taylor data at $s=\alpha/C$ of the polynomial
$g(s)=s^3\mathscr P_0+s^2\mathscr P_1+s\mathscr P_2+\mathscr P_3$:
the two left-hand sides above are $C^2g'(\alpha/C)$ and $C^3g(\alpha/C)$ respectively.
The repeated factor needed here is still guaranteed by the two identities already listed.

Write $(\alpha\beta-C^2)^3\mathscr P=(\alpha^2-C^2)^2K$.
The remaining polynomial $K$ contains only even powers of $C$, with the four coefficients
\begin{align*}
 [C^0]K&=3\alpha^3(\alpha+e)^3,\\
 [C^2]K&=-\alpha(\alpha+e)
 [3\alpha^2+3\alpha e+2e^2+4\alpha^2(\alpha+e)^2],\\
 [C^4]K&=\alpha(\alpha+e)(1+4\alpha^2+4\alpha e+3e^2),\\
 [C^6]K&=e^2-1.
\end{align*}
Substituting back $e=\beta-\alpha$ gives $K=(\alpha\beta)^2\mathscr T(C^2/(\alpha\beta))$, where
$$
 \begin{aligned}
 \mathscr T(s)={}&3\alpha\beta
 +(-2\alpha^2+\alpha\beta-2\beta^2-4\alpha^2\beta^2)s\\
 &+\alpha\beta(1+3\alpha^2-2\alpha\beta+3\beta^2)s^2
  +\alpha\beta((\alpha-\beta)^2-1)s^3.
 \end{aligned}
$$
Here $s$ is the polynomial variable. This yields the exact factorization
\begin{equation}\label{eq:P-to-T}
 \mathscr P=
 \frac{(\alpha^2-C^2)^2(\alpha\beta)^2}{(\alpha\beta-C^2)^3}
 \mathscr T\left(\frac{C^2}{\alpha\beta}\right).
\end{equation}

\subsection{Bernstein coefficients on the actual intervals}
For a real polynomial $f$ of degree at most $3$, write on $0\le y\le1$
$$
 f(y)=\sum_{j=0}^3b_j\binom3j y^j(1-y)^{3-j}.
$$
Evaluating and differentiating at $y=0,1$ gives
$$
 b_0=f(0),\quad b_1=f(0)+\frac{f'(0)}3,\quad
 b_2=f(1)-\frac{f'(1)}3,\quad b_3=f(1).
$$
Thus only endpoint data are needed,
and one does not have to expand the entire polynomial obtained after the affine change of variable.
The six data used in the two branches are
\begin{align*}
 \mathscr T(0)&=3\alpha\beta,\\
 \mathscr T'(0)&=-2\alpha^2+\alpha\beta-2\beta^2-4\alpha^2\beta^2,\\
 \mathscr T\left(\frac\alpha\beta\right)
 &=\frac{\alpha(1-\alpha^2)(\beta-\alpha)(\alpha+\beta)^2}{\beta^2},\\
 \mathscr T'\left(\frac\alpha\beta\right)
 &=-\frac{(1-\alpha^2)(\alpha+\beta)(3\alpha^2-3\alpha\beta+2\beta^2)}\beta,\\
 \mathscr T\left(\frac1{\alpha\beta}\right)
 &=-\frac{(1-\alpha^2)(1-\beta^2)(1+\alpha\beta)}{(\alpha\beta)^2},\\
 \mathscr T'\left(\frac1{\alpha\beta}\right)
 &=-\frac{(1-\alpha^2)(1-\beta^2)(3+4\alpha\beta)}{\alpha\beta}.
\end{align*}

If $\alpha<\beta$, then $0<C<\alpha<\beta<1$.
The actual interval is $0<C^2/(\alpha\beta)<\alpha/\beta$, so we take $y=C^2/\alpha^2\in(0,1)$,
which makes $f(y)=\mathscr T(\alpha y/\beta)$. By the endpoint rule,
\begin{align*}
 b_0&=\mathscr T(0)=3\alpha\beta,\\
 b_1&=\mathscr T(0)+\frac{\alpha}{3\beta}\mathscr T'(0)
  =\frac{\alpha}{3\beta}
  [7\beta^2+\alpha\beta-2\alpha^2-4\alpha^2\beta^2],\\
 b_2&=\mathscr T(\alpha/\beta)-\frac{\alpha}{3\beta}\mathscr T'(\alpha/\beta)
  =\frac{\alpha(1-\alpha^2)(5\beta-3\alpha)(\alpha+\beta)}{3\beta},\\
 b_3&=\mathscr T(\alpha/\beta)
  =\frac{\alpha(1-\alpha^2)(\beta-\alpha)(\alpha+\beta)^2}{\beta^2}.
\end{align*}
All of them are strictly positive; for $b_1$ one may also use
$$
 7\beta^2+\alpha\beta-2\alpha^2-4\alpha^2\beta^2
 =4(1-\alpha^2)\beta^2+3(\beta^2-\alpha^2)+\alpha(\alpha+\beta)>0.
$$
The Bernstein basis functions are non-negative on $[0,1]$ and sum to $1$, so $\mathscr T>0$.
In this branch $\alpha\beta-C^2>0$, and \eqref{eq:P-to-T} gives $\mathscr P>0$.

If $\alpha>\beta$, then $0<\beta<\alpha<C<1$.
The actual interval is $\alpha/\beta<C^2/(\alpha\beta)<1/(\alpha\beta)$, so we take
$$
 y=\frac{C^2-\alpha^2}{1-\alpha^2}\in(0,1),\qquad
 \mathscr J(y)=-(\alpha\beta)^2
 \mathscr T\left(\frac{\alpha^2+(1-\alpha^2)y}{\alpha\beta}\right).
$$
Using the data at the two endpoints $\alpha/\beta$ and $1/(\alpha\beta)$ together with the chain rule,
its Bernstein coefficients are
\begin{align*}
 \widetilde b_0&=\mathscr J(0)
  =\alpha^3(1-\alpha^2)(\alpha-\beta)(\alpha+\beta)^2,\\
 \widetilde b_1&=\mathscr J(0)+\mathscr J'(0)/3\\
 &=\frac{\alpha(1-\alpha^2)(\alpha+\beta)}3
  (3\alpha^2-3\alpha\beta+3\alpha^3\beta+2\beta^2-5\alpha^2\beta^2),\\
 \widetilde b_2&=\mathscr J(1)-\mathscr J'(1)/3
  =\frac{\alpha(1-\alpha^2)(1-\beta^2)}3(3\alpha-\beta+4\alpha^2\beta),\\
 \widetilde b_3&=\mathscr J(1)=(1-\alpha^2)(1-\beta^2)(1+\alpha\beta).
\end{align*}
These coefficients are also all strictly positive. The bracket in $\widetilde b_1$ can be written as
$$
 3\alpha(\alpha-\beta)+3\alpha^2\beta(\alpha-\beta)
 +2\beta^2(1-\alpha^2)>0,
$$
and $3\alpha-\beta+4\alpha^2\beta>0$. Hence $\mathscr J>0$, and therefore $\mathscr T<0$.
In this branch $\alpha\beta-C^2<0$, so the prefactor in \eqref{eq:P-to-T} is negative,
and again $\mathscr P>0$.

\subsection{The equal-index case and strict initial separation}
If $\alpha=\beta$, the boundary relations together with $\sigma>0$ give $C=\alpha$.
We still have $0<\sigma<1$;
substituting $C=\alpha$ into $\mathscr P_0,\dots,\mathscr P_3$ of Section~\ref{sec:cubic-polynomial}
and combining gives
$$
 \mathscr P(\alpha,\sigma,\alpha)
 =4\alpha^4(1-\alpha^2)(1-\sigma)^2,\qquad
 \mathcal L=\alpha(1+\alpha)(1-\sigma)>0.
$$
From the general formula \eqref{eq:cubic-P} we then get
$$
 c_3=\frac{4\alpha(1-\alpha)\sigma(1-\sigma)}
 {3(1+\alpha)^3\delta^3}>0.
$$
Hence, for every off-axis boundary parameter,
we have $G(\xi,\theta_C(\xi))=c_3\xi^3+O(\xi^5)$ with $c_3>0$.
Using $G_\theta(0,0)>0$ and the oddness of the two local branches then gives
$$
 \theta_C(\xi)-\theta_R(\xi)
 =\frac{c_3}{G_\theta(0,0)}\xi^3+O(\xi^5)>0
$$
for all sufficiently small positive $\xi$ at each fixed parameter.
This gives only the local ordering of the curves;
disjointness throughout the candidate sector still follows from the first-intersection argument in the main text.

\section*{Acknowledgements}
AI tools were used as an aid in the preparation of this paper. Specifically,
they assisted with the proof of Proposition~\ref{lem:N-positive}
(whose argument involves Lemma~\ref{lem:B1-positive}; the proof of that lemma, however,
is the author's own and not the version supplied by the AI tools),
with Proposition~\ref{prop:three-point-counterexample},
and with the computation and proof of the coefficient $c_3>0$ in Appendix~\ref{app:cubic}.
The disjointness method of the ridge line and the coupling line used in the proof of the main
theorem remains attributed to the author;
the AI tools played no part in devising or justifying that method.
The author recomputed and checked by hand all of the material produced with AI assistance,
and takes full responsibility for the final content of this paper.

\end{document}